\documentclass[preprint,10pt,authoryear]{elsarticle}
\usepackage{lmodern,amsmath,amssymb,amsthm,booktabs,xcolor,multirow}
\usepackage[breaklinks=true,hidelinks]{hyperref}
\usepackage{url}
\usepackage{geometry}
\usepackage{pdfpages}
\journal{Journal of Food Engineering}
\biboptions{sort&compress}

\newcommand{\fig}[3]{\begin{figure}[htbp]\centering\includegraphics[width=#2\linewidth]{fig/#1.pdf}\caption{#3}\label{fig:#1}\end{figure}}

\newcommand{\mm}{\,\mathrm{mm}}
\newtheorem{proposition}{Proposition}
\begin{document}
\begin{frontmatter}
\title{Putting a New Spin on Microwave Reheating Through Evolutionary Plate Design}
\author[haifa,ju,a]{Teddy Lazebnik\corref{cor}}
\address[haifa]{Department of Information Science, University of Haifa, Haifa, Israel}
\address[ju]{Department of Computing, J\"onk\"oping University, J\"onk\"oping, Sweden}
\address[a]{Corresponding author: \url{teddy.lazebnik@ju.se}}

\begin{abstract}
Uneven microwave reheating leaves some regions of a meal overheated while others remain insufficiently heated, compromising food quality, user experience, and potentially food safety. Although turntables redistribute electromagnetic exposure, they preserve the radial position of each food element, limiting their ability to eliminate temperature gradients. In this study, we investigate whether reshaping the dinner plate can overcome this limitation. Combining electromagnetic and thermal modelling with evolutionary optimization, we designed a radially symmetric plate with less than 2~mm of surface relief. Across 186 simulated exposure patterns rooted in commercial microwave ovens, the optimized plate reduced heating nonuniformity by 11.25\% on average, while decreasing mean temperature rise by only 1.13\%. Physical experiments using 3D-printed plates in domestic microwave ovens reproduced the numerically predicted improvements with 92\% agreement. These findings demonstrate the potential of passive dinnerware design to improve microwave reheating uniformity without modifying the appliance or increasing its operational complexity.
\end{abstract}

\end{frontmatter}

\section{Introduction}
A household microwave is expected to accomplish the deceptively simple task of reheating yesterday's dinner within minutes while ensuring that the first and last mouthfuls are equally warm \citep{ghimire2025comprehensive,kumar2026robustness}. Microwave energy can be deposited throughout a moist food, and the rate of deposition varies from place to place. Waves reflected by the cavity walls interfere, while the food absorbs and scatters the field. During a short cycle, conduction may have too little time to smooth the resulting temperature differences \citep{james,R36,R62,liu}. A turntable can take a slice of pizza on five trips around the oven without ever giving its centre a turn at the edge.

In a Consumer Reports survey covering 36,707 over-the-range microwave ovens purchased between 2015 and 2025, owners reported uneven heating for 4\% of appliances \citep{owner}. This figure describes reported appliance problems. Individual meals can heat unevenly even in a functioning oven. A hot surface can conceal an internal cold region \citep{measure,R37}, and a satisfactory mean temperature alone provides limited information about microbial inactivation \citep{safety,R69,R73}. Thus, indicating a widespread issue rather than anecdotal events.   

Indeed, over the years, multiple attempts and methods have been proposed to counter this challenge. A large group focused on the microwave itself with methods such as multiple components interacting through their positions and dielectric properties \citep{R37,R48,R74,R47}; engineering approaches redistribute power through stirrers, rotating elements, and source control \citep{R52,R49,stir,R63,R41,R53,zhou}; and applicator geometry and phase control offer additional degrees of freedom \citep{verma,R00,shift,R14,R70,R76,R85}. Moreover, the food itself can be redesigned to since edges, thickness, and aspect ratio influence heating \citep{R02,R57,R46,R58,R59}. Certainly, shape optimization has been applied to single and multiple samples \citep{deng} and to multivariable product design \citep{ml}. 

Despite these successes, changing the microwave is complex and expensive, and controlling the food is, more often than not, unrealistic. Hence, at home, the serving vessel may be easier to change than the meal. Following this line of thought, the vessel and the placement of the load can both affect reheating \citep{pitch,R79}. Ceramic supports alter heating in porous and composite loads \citep{R03,R04,R05,R43}. Container walls, gaps and bottom layers also influence deposition \citep{R06,R07,R08,R56,R54,dims,yu}. Passive structures include focusing slabs and patterned surfaces \citep{R17,diffuse,ceramic,song}. Packaging studies have tested susceptors and structures surrounding ready-to-eat rice \citep{R39,R60,R29,R30}. A package designer often knows the fill depth, whereas a household plate must accommodate many loads.

Based on this idea, in this study, we explore whether a passive change in plate geometry could improve reheating for shallow portions. We used a flat reference to characterize the radial heating pattern and designed one plate for a defined range of that pattern. 

\section{Materials and methods}
Methodologically, we organized the study in six steps. First, we characterized the exposure on a flat reference. Second, we modelled heating during rotation. Third, we encoded a smooth plate surface. Fourth, we evolved candidate profiles. Fifth, we tested the selected profile under changed conditions. Finally, we conducted a paired physical experiment for the printed plate and a flat control. Fig.~\ref{fig:plan} provides a schematic view of the study design. 

Importantly, the computational comparison held the oven, incident pattern, food volume, and heating schedule fixed within each pair. Only the upper surface of the plate changed. We used a circular portion to design the plate, then relaxed the assumptions about footprint and position separately. This sequence let us distinguish the response to the surface profile from the response to moving food across that profile.

\fig{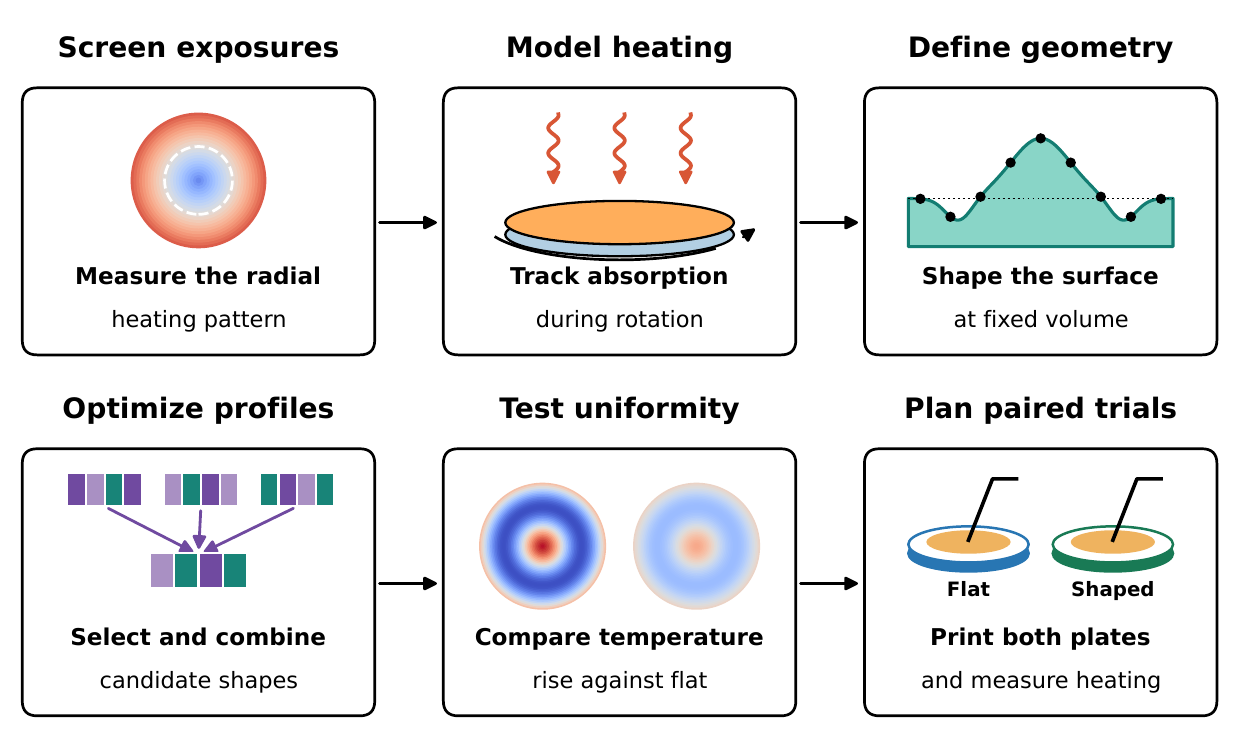}{.92}{Schematic view of the study design.}
\begin{figure}[htbp]\centering
\includegraphics[width=.74\linewidth]{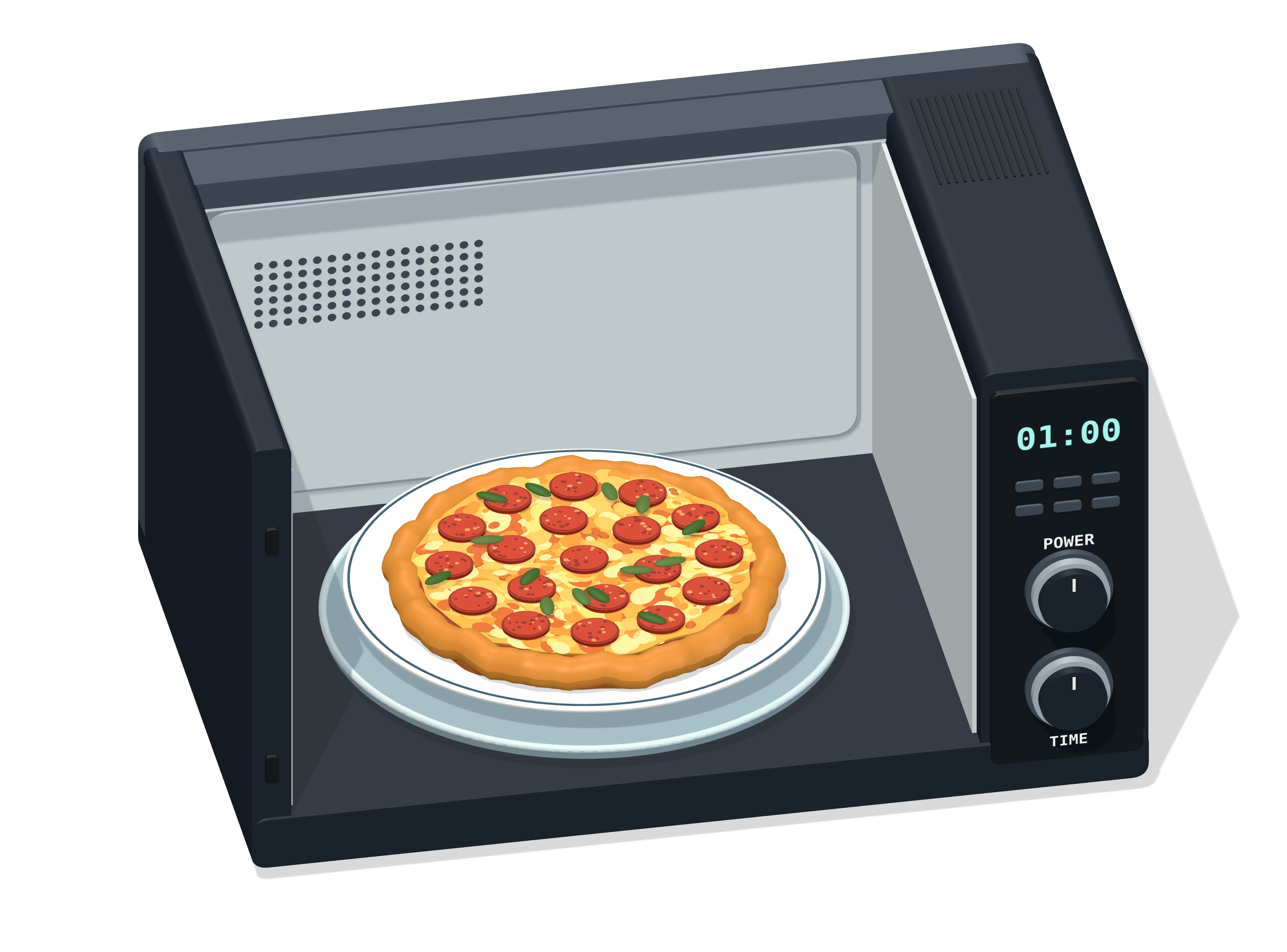}
\caption{Conceptual cutaway showing the plate, food and turntable.}\label{fig:oven}
\end{figure}

\subsection{Continuous heating during rotation}
We chose 60~s to match the model-food exposure of \citet{new1}, who used 6~rpm for rotary tests. We set 5~rpm following the 12~s rotation period reported by \citet{turn12}. Together these settings give five complete turns, equalizing angular dwell time at each radius. At 2.45~GHz we solved for normal-incidence reflections in each air--food--plate--air column \citep{byrnes,R16}. We used a plate permittivity of $5+0.04i$ and insulated axial diffusion in the food with diffusivity $1.4\times10^{-7}$~m$^2$/s. The food conformed to the plate and had a level upper surface. The properties remained constant throughout heating \citep{R19,R10,R67,R40}.

We divided the disk into 128 equal-area rings and sampled 128 angles per ring. At each radius, we calculated how much of the incident wave entered the food and how much returned after reflection at the lower interfaces. The squared magnitude of the combined electric field, multiplied by the dielectric loss factor and free-space wavenumber, gave the deposition profile per unit incident intensity. We sampled this profile at the midpoints of 48 depth intervals. The incident pattern varied with angle, while the local layer thicknesses stayed fixed as the plate turned.

We expanded the depth profile in cosine functions to impose zero heat flux at the upper and lower surfaces. The constant term describes the column mean. Higher terms describe gradients that decay by diffusion, with finer gradients decaying faster. We integrated each term over the exposure, combining it with the angular variation experienced by the moving column. This approximation allows heat to move through the food depth and omits exchange between neighbouring columns. It also treats the incident field as independent of the load. Appendix~A describes the implications of these assumptions for the solution.

Formally, let $I(r,\theta)$ denote the incident microwave intensity at a radial distance $r$ from the rotation axis and an angular position $\theta$. Assuming a constant angular velocity, the time-averaged intensity experienced by a material point over a complete revolution is given by \(\bar{I}(r) = \frac{1}{2\pi} \int_{0}^{2\pi} I(r,\theta)\,\mathrm{d}\theta\). During the optimization process, we used $\bar{I}(r)$ to reduce the computational cost of evaluating candidate geometries while preserving the radial variation in electromagnetic exposure. During the subsequent evaluation, we retained the angular harmonics of the incident intensity to account for the temporal sequence of energy deposition, as heat deposited earlier in the heating cycle has more time to diffuse through the food. Appendix A.2--A.3 provide the detailed electromagnetic model and thermal solution.

To quantify heating uniformity, let $v(\mathbf{x})$ denote the local temperature rise at position $\mathbf{x}$ within the food domain $\mathcal{V}$ at the end of the heating cycle. We define the volume average of an arbitrary scalar field $f$ as \(\langle f \rangle = \frac{1}{|\mathcal{V}|} \int_{\mathcal{V}} f(\mathbf{x})\,\mathrm{d}V\). We quantified heating nonuniformity using the coefficient of variation of the temperature rise, $U$, and the relative percentage improvement  over the flat reference plate, $J$, as follows: \(U = \sqrt{\langle v^2 \rangle-\langle v \rangle^2}/ \langle v \rangle\) such that \(J = 100\left(1-U/U_{\mathrm{flat}}\right)\), where $U_{\mathrm{flat}}$ denotes the heating nonuniformity obtained  using the flat reference plate under otherwise identical conditions. A value of $U=0$ corresponds to perfectly uniform heating, whereas larger values indicate greater spatial variability. As $U$ is invariant under multiplication of the temperature rise by a positive constant, this metric allows heating uniformity to be assessed independently of the overall magnitude of the temperature rise.

For example, a fall in $U$ from 0.30 to 0.27 gives $J=10\%$. The mean temperature rise could decrease at the same time. We therefore retained the mean rise for each member of a pair and calculated its percentage change separately. For both endpoints we formed the contrast within each matched case before averaging. This gives equal weight to cases with different flat-plate values.

\subsection{Selection of exposure conditions}
The nominal disk had a mean fill depth of 10~mm and relative permittivity $52+14i$. To characterize the radial distribution of energy in a rotating load \citep{new1,R38}, we calculated the ratio of two volume-averaged temperature rises on the flat control \(C={\langle v_{\rm flat}\rangle_{r\le40\mm}}/{\langle v_{\rm flat}\rangle_{r\le80\mm}}\). The numerator covers the central quarter of the footprint. We fixed $C\le0.90$ as the eligibility rule before generating the evaluation fields. Under uniform fill and complete turns, $C$ equals the corresponding ratio of incident intensities averaged over angle. 

We chose the threshold after exploratory modelling to identify a measurable radial imbalance. A value of $C=0.90$ means that the inner quarter receives 90\% of the disk mean. Conservation of the area-weighted mean then puts the outer three quarters at approximately 103.3\% of the disk mean. Two fields with this same ratio can still differ in the number and location of their radial peaks. We retained the complete field for the heating calculation and used the ratio only to assign eligibility. The outcome on the shaped plate played no part in that assignment. (Appendix B.4 gives the sampling and screening rules.)

We considered two uses for the resulting design. In the first, every portion was heated on the shaped plate. In the second, the reference measurement determined which plate to use. A field assigned the flat plate contributed zero gain to the second comparison and remained in the denominator. This allowed us to estimate the benefit of choosing between plates across the full set of exposures.

\subsection{Genetic optimization and evaluation}
We generated 192 training fields by independently sampling cavity dimensions within the appliance ranges in Table~S1, placing a hypothetical source near either of two walls and drawing an observation height of 26--38~mm. For each cavity we superposed the 12 modes nearest 2.45~GHz, squared the field magnitude and mixed the normalized intensity with a 25\% uniform background \citep{zhou}. (Appendix A.1 provides the mode equations and Appendix B.4 provides the sampling distributions.)

Specifically, we sampled width, height and depth independently over 306--398, 210--251 and 308--470~mm, respectively. Each draw also specified the source location as fractions of the three cavity dimensions. With equal probability we interchanged its two horizontal coordinates to vary the wall nearest the source. We enumerated 486 candidate modes using nine indices along each horizontal direction and six along the vertical. For each of the 12 retained modes we evaluated its amplitude at the source and observation plane and weighted it by its frequency separation from the drive, including a common damping term. We added the complex amplitudes before squaring so that interference between modes was preserved. Normalization to unit disk mean isolated differences in the spatial distribution of exposure. Each draw represents a hypothetical cavity configuration. The 192 draws are independent of the 400 configurations used for evaluation.

We minimized mean $U/U_{\rm flat}$ over the 71 eligible fields in 100 genetic searches of 72 profiles and 100 generations \citep{holland,ga,select96}. We refined the best finalist under coefficient bounds and repeated the search on all 192 fields as a control (Appendix B.2--B.4 provides the algorithm and numerical settings).

Each population contained the flat plate at initialization. At every update, we retained the three lowest-loss candidates and filled the other 69 positions by recombination. For each parent, we drew three candidates with replacement and selected the one with the smallest loss. Each coefficient of the offspring came from either parent with equal probability. We then perturbed each coefficient independently with probability 0.13, using Gaussian noise whose standard deviation declined from 0.5 to about 0.1~mm over the search. Values outside the allowable range were clipped to the nearest bound.

To reduce the cost of evaluating candidates, we combined pairs of adjacent rings and interpolated the first two thermal moments from a thickness lookup table with 0.01~mm spacing. We re-evaluated each run's finalist on 128 rings using direct moment calculations. We selected the one with the lowest training loss and refined its coefficients using bounded L-BFGS-B \citep{lb95}. 

The analytic fields supplied a second way to generate radial variation. We combined a linear trend and a cosine in $u$ with angular variation whose mean over a turn was one. We sampled the amplitudes independently and rejected combinations that could produce a nonpositive radial factor. Both families used the same thermal solver. Comparing them tests dependence on the exposure generator, while the component checks in Appendix~C address the numerical implementation. The four combinations of depth and permittivity for a given field share one spatial pattern. We therefore resampled field identifiers with replacement and kept all four combinations together. We took the 2.5th and 97.5th percentiles of the resulting means. The standard errors on the search trajectory instead quantify variation among the 100 independent optimization runs on a common dataset. We evaluated a selection rule that assigns the plate to eligible fields and the flat plate elsewhere. A sensitivity analysis added Gaussian error with standard deviation 0.05 to $C$. To examine transfer, we also crossed the modal fields with depths of 11, 16, 21 and 26~mm and permittivities of $22+6i$, $39+11i$ and $56+16i$.

\subsection{Local changes in three rotating portions}
We centred three idealized footprints with identical nominal properties and mean depth of 10~mm, conserving volume between plates. In cavity C we assumed that 20\% of 600~W reached the reference disk and used a volumetric heat capacity of 3.6~MJ~m$^{-3}$~K$^{-1}$ (Appendix B.5 provides the masks and reconstruction). For each plate $p$, we compared the local mid-depth rise to its own volume mean using $e_p(x)=|v_p(x)/\langle v_p\rangle-1|$. The mapped reduction $G(x)=100[e_{\rm flat}(x)-e_p(x)]$ is expressed in percentage points. We counted the fraction of occupied pixels with $G>0$ in coordinates attached to the food.

We represented the pizza slice by a circular sector, the pretzel by connected strands with openings and the potato cake by a disk. We rasterized each footprint on a 0.3125~mm grid, excluded unoccupied pixels and adjusted the free surface to conserve volume over the occupied area. The two depth samples nearest the midplane supplied the local rise. All 48 depth samples contributed to $U$, with weights proportional to local depth. Thus a small decrease in deviation counts as a full improved pixel in the area statistic but contributes little to the change in $U$. The food names identify shapes only. We assigned the same material properties to each mask to isolate the influence of footprint.

\subsection{Effect of food placement}
In the same 186 eligible modal fields we displaced circular portions of diameter 80, 100 and 120~mm in 2~mm steps, matching volume and horizontal centre of mass between plates. We used the turn-averaged source and nominal fill (Appendix B.6 provides the integration method). For a flat plate of uniform fill, the geometric centre of the disk is also its horizontal centre of mass. On a shaped plate, a thicker part of the portion carries more mass. Simply translating the two outlines by the same distance would therefore give slightly different mass trajectories. At each prescribed offset we solved for the translation of the shaped-plate footprint that reproduced the flat-plate centre of mass. We integrated the covered fraction of each ring and checked that the entire portion lay within the 80~mm active radius. The largest offsets were consequently 40, 30 and 20~mm for the three diameters. We compared each shaped portion with its flat counterpart at the same offset.

\subsection{Sensitivity analysis}
We varied heating time, rotation rate, free-space wavelength, nominal fill depth, complex permittivity and thermal diffusivity separately. We retained the selected plate, the 186 baseline fields and all four load perturbations (Appendix G provides the ranges and partial-turn solution). Namely, for each sweep we changed one input at a time around the reference values. We varied duration from 30 to 90~s, speed from 2.5 to 7.5~rpm and frequency from 2.40 to 2.50~GHz. We converted the latter to free-space wavelength using $\lambda_0=c/f$. At each frequency we retained the same cavity and source coordinates, selected the nearest modes again and updated the layer calculation. For incomplete turns we integrated the actual angular exposure up to switch-off. Rounding to a full turn would erase part of the effect of changing speed. The food sweeps covered nominal depths of 8--12~mm, permittivity multipliers of 0.8--1.2 and diffusivities of $1.0$--$1.8\times10^{-7}$~m$^2$/s. Each nominal depth retained the original $\pm0.25$~mm perturbations. 

\subsection{Paired physical comparison}
Both the optimized and flat reference plates were fabricated using a Bambu Lab P2S 3D printer (Bambu Lab, Shenzhen, China)
\citep{bambu2025p2s}, employing fused filament fabrication (FFF)
with heat-resistant polycarbonate (PC) filament
\citep{bambuPC}. Both plates were manufactured from the same
filament batch to minimize variability in their material properties. Following fabrication, we assessed the dimensional accuracy, surface geometry, base flatness, and stability of both plates against their corresponding computer-aided design (CAD) models. We classified each oven using three separate flat reference disks. In five ovens we tested six foods in five preparation blocks each. Within each block we split one batch into two matched portions and randomized plate order.

We measured plate thickness at 5~mm intervals along two perpendicular diameters and checked for rocking and turntable clearance. For each screening run we prepared a fresh disk of mashed potato, 160~mm in diameter with a mean depth of 10~mm. We averaged the three ratios for each oven and kept the screening runs separate from the paired trials. The six test foods were mashed potato, rice, short pasta, diced chicken, pizza and lasagna. We recorded actual thickness and gaps beneath portions that did not conform to the relief.

We prepared 30 pairs, each consisting of two fresh specimens from the same batch. We matched their masses to within 1\% and their initial mean temperatures to within 0.5~K. We equilibrated the food to $5\pm1\,^\circ$C and allowed the plate and cavity to return to $22\pm2\,^\circ$C between runs. We recorded the number of turns during exposure because actual turntable speeds could differ from the simulated speed.

We centred each portion, heated it for 60~s at the 600~W setting, and recorded rotation and input energy. We measured temperature rise at 24 sites and computed volume-weighted $U$ \citep{measure}. The primary contrast was shaped minus flat within pairs (Appendix F provides the sample preparation, timing, site layout, and analysis).

\clearpage
\section{Results}
We first traced how the profile evolved and measured the gain on independent fields. We then examined where the temperature distribution changed within a portion and whether moving the portion altered the advantage over a flat plate. Then, we varied the operating conditions and food properties to identify which departures from the design conditions mattered most. Finally, we report the paired physical comparison ability to reproduce the simulated results.

Figure~\ref{fig:curve} shows the evolution of the mean improvement in heating uniformity relative to the flat reference plate across 100 independent runs of the genetic algorithm, alongside the corresponding geometric evolution of the plate in the selected run. The algorithm exhibited rapid initial convergence, achieving a mean improvement of 7.022\% after the first generation and 10.103\% after six generations. During this period, two distinct peaks gradually merged into a broad central elevation surrounded by an annular recess. By generation 21, the mean improvement reached 11.173\%, with a standard error of 0.004 percentage points. The remaining 79 generations contributed an additional improvement of only 0.079 percentage points (Appendix B.3 provides the trajectory selection rule).

\fig{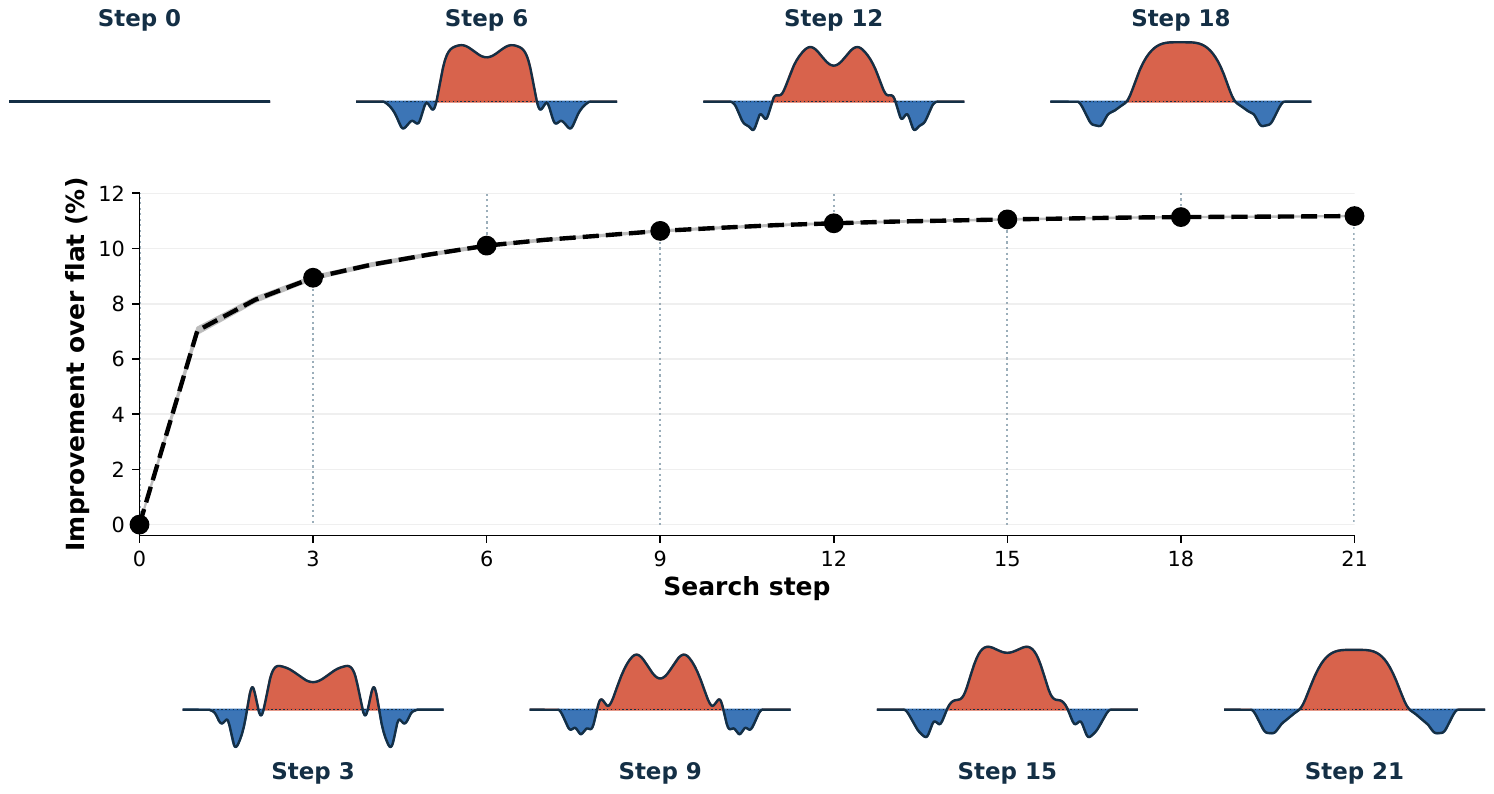}{.88}{Mean improvement $\pm$ one standard error across 100 searches. Step zero is the flat reference. Sections from the selected run show heights above (red) and below (blue) 5~mm every three updates.}

Following the convergence of the genetic algorithm, we evaluated the performance of the optimized plate across 400 independently generated modal fields, of which 186 satisfied the flat-reference criterion. Across these fields, the optimized plate reduced heating nonuniformity by an average of 11.250\% (95\% CI: 10.284--12.203\%), accompanied by a modest reduction of 1.135\% in the mean temperature rise. Specifically, the optimized plate improved heating uniformity in 695 of the 744 evaluated cases (93.414\%), outperforming the flat plate across all four load settings in 170 fields, partially improving performance in nine fields, and yielding no improvement in seven fields. The median field-level improvement was 13.020\% (IQR: 6.762--16.477\%). To examine the robustness of these findings to the electromagnetic field generation method, we repeated the evaluation using 200 independently generated analytical fields. Among the 73 qualifying fields, the mean improvement was 11.257\% (95\% CI: 9.496--12.953\%), closely matching the results obtained using the modal fields (Appendix C provides independent verification of the numerical model components). We subsequently examined the importance of the flat-reference criterion by evaluating the optimized plate across the remaining 214 modal fields. None of the 856 corresponding cases exhibited improved performance, with heating nonuniformity increasing by 30.604\% on average. Consequently, applying the optimized plate indiscriminately across all 400 fields increased nonuniformity by 11.142\%, whereas selecting between the optimized and flat plates according to the reference criterion reduced it by 5.231\% (95\% CI: 4.531--5.938\%). Introducing measurement uncertainty into the reference criterion slightly reduced this improvement to 5.033\%. Finally, to distinguish the contributions of electromagnetic exposure and food properties, we conducted two additional evaluations. Optimizing the plate across all 192 training fields yielded a negligible mean improvement of $-0.007\%$ (95\% CI: $-0.476$--0.486\%) across the 400 evaluation fields. Similarly, retaining the optimized geometry and the 186 qualifying fields while expanding the range of food properties reduced the mean improvement to 0.786\% (95\% CI: 0.648--0.923\%), with only 1,123 of 2,232 cases (50.314\%) exhibiting improved heating uniformity. 

Figure~\ref{fig:winner} presents the optimized plate geometry from multiple perspectives, alongside its cross-sectional height profile along the diameter. The resulting geometry is characterized by a broad central elevation surrounded by an annular recess. Specifically, the plate reaches its maximum thickness of 6.371~mm at the centre, gradually decreases to a minimum thickness of 4.412~mm at a radial distance of 66.205~mm, and subsequently returns to the reference thickness of 5~mm at the boundary of the active region. Despite a relatively small peak-to-trough difference of 1.959~mm, the optimized geometry substantially redistributes the local food depth. For a uniformly levelled portion with a nominal depth of 10~mm, the resulting food thickness ranges from 8.629~mm at the centre to 10.588~mm above the annular recess. As such, the optimized geometry introduces a spatial variation in food thickness equivalent to 19.590\% of the nominal depth while preserving the total food volume.

\fig{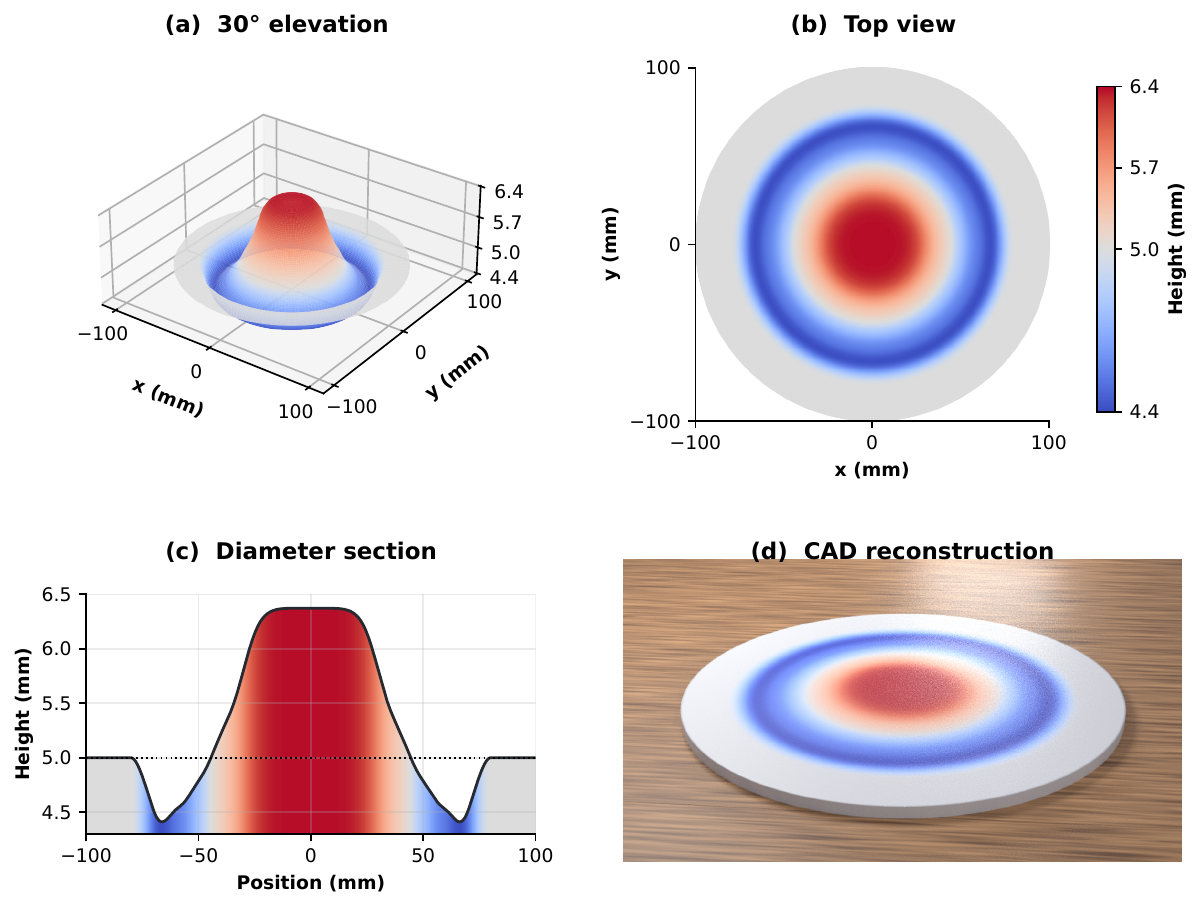}{1}{Selected radial surface. The oblique view, plan, diameter section and CAD (Computer-Aided Design) rendering share a height scale. The section exaggerates vertical relief.}

Figure~\ref{fig:change} presents the spatial distribution of the improvement in heating uniformity achieved by the optimized plate relative to the flat reference plate for three representative food geometries, namely, a pizza slice, a pretzel, and a potato cake. These geometries were selected to examine how different spatial distributions of food across the optimized surface influence its performance. Following five complete revolutions, the optimized plate reduced the normalized local deviation from the mean temperature rise across 89.624\%, 85.766\%, and 85.375\% of the respective food footprints. Although localized regions of increased deviation were observed in all three cases, the overall volume-based heating nonuniformity decreased by 25.622\%, 26.600\%, and 25.352\%, respectively. Interestingly, while the pizza slice exhibited the largest proportion of improved area, the pretzel demonstrated the greatest reduction in overall heating nonuniformity. Specifically, for the pretzel, the range of mid-depth temperature rises narrowed from 0.945--3.481~K to 1.373--2.992~K, despite a slight decrease in the volume-averaged temperature rise from 2.986 to 2.886~K. These findings illustrate how the optimized geometry can simultaneously increase the minimum and decrease the maximum local temperature rise, thereby improving heating uniformity across geometrically diverse portions. 

\fig{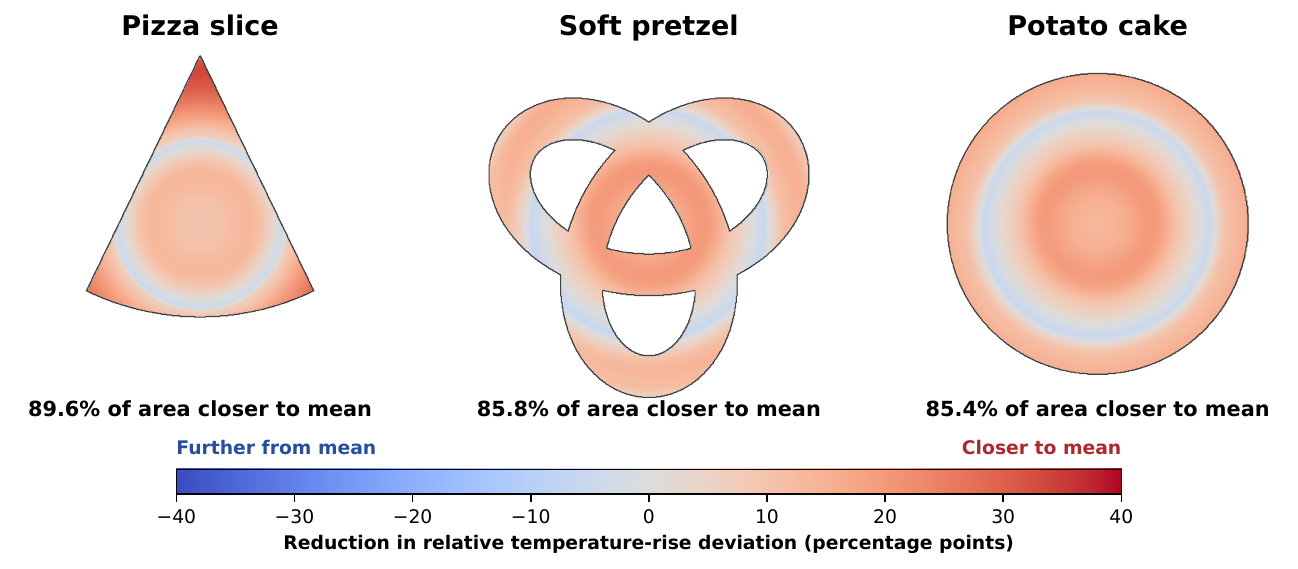}{1}{Local change after 60~s of rotation at 5~rpm in one simulated field. Red indicates a smaller normalized deviation from the mean and blue a larger one. Percentages describe area. All three footprints rotate about their own centroid.}

Figure~\ref{fig:sensitivity} presents the sensitivity of the mean improvement in heating uniformity achieved by the optimized plate relative to the flat reference plate to six physical and operational parameters, namely, heating duration, rotation rate, electromagnetic wavelength, food thickness, relative permittivity, and thermal diffusivity. All six analyses reproduced the baseline improvement of 11.250\% under the original operating conditions. Increasing the heating duration from 30 to 90~s increased the mean improvement from 8.582\% to 13.448\%. In contrast, varying the rotation rate between 2.5 and 7.5~rpm resulted in a variation of less than 0.170 percentage points, indicating relatively low sensitivity to rotation speed within the investigated range. Increasing the relative permittivity and thermal diffusivity of the food increased the mean improvement from 7.810\% to 12.904\% and from 9.861\% to 12.541\%, respectively. The greatest sensitivity was observed for food thickness and electromagnetic wavelength. Specifically, nominal food thicknesses of 9.5, 10, and 10.5~mm yielded mean improvements of 10.885\%, 11.250\%, and 11.430\%, respectively. Interestingly, deviations from the nominal design thickness produced an asymmetric response. While increasing the food thickness to 12~mm retained an improvement of 8.334\%, decreasing it to 8~mm increased heating nonuniformity by 12.498\%, with a reversal in performance occurring between 8 and 8.5~mm. Similarly, varying the electromagnetic wavelength away from its baseline value substantially reduced the effectiveness of the optimized geometry, yielding mean improvements of 1.009\% and $-0.362\%$ at wavelengths of 119.917 and 124.914~mm, respectively, with both corresponding 95\% confidence intervals including zero. As the electromagnetic fields were selected under the original operating frequency of 2.45~GHz, these findings quantify the transferability of the optimized geometry across frequencies (Appendix G provides the detailed sensitivity analysis procedure). 

\fig{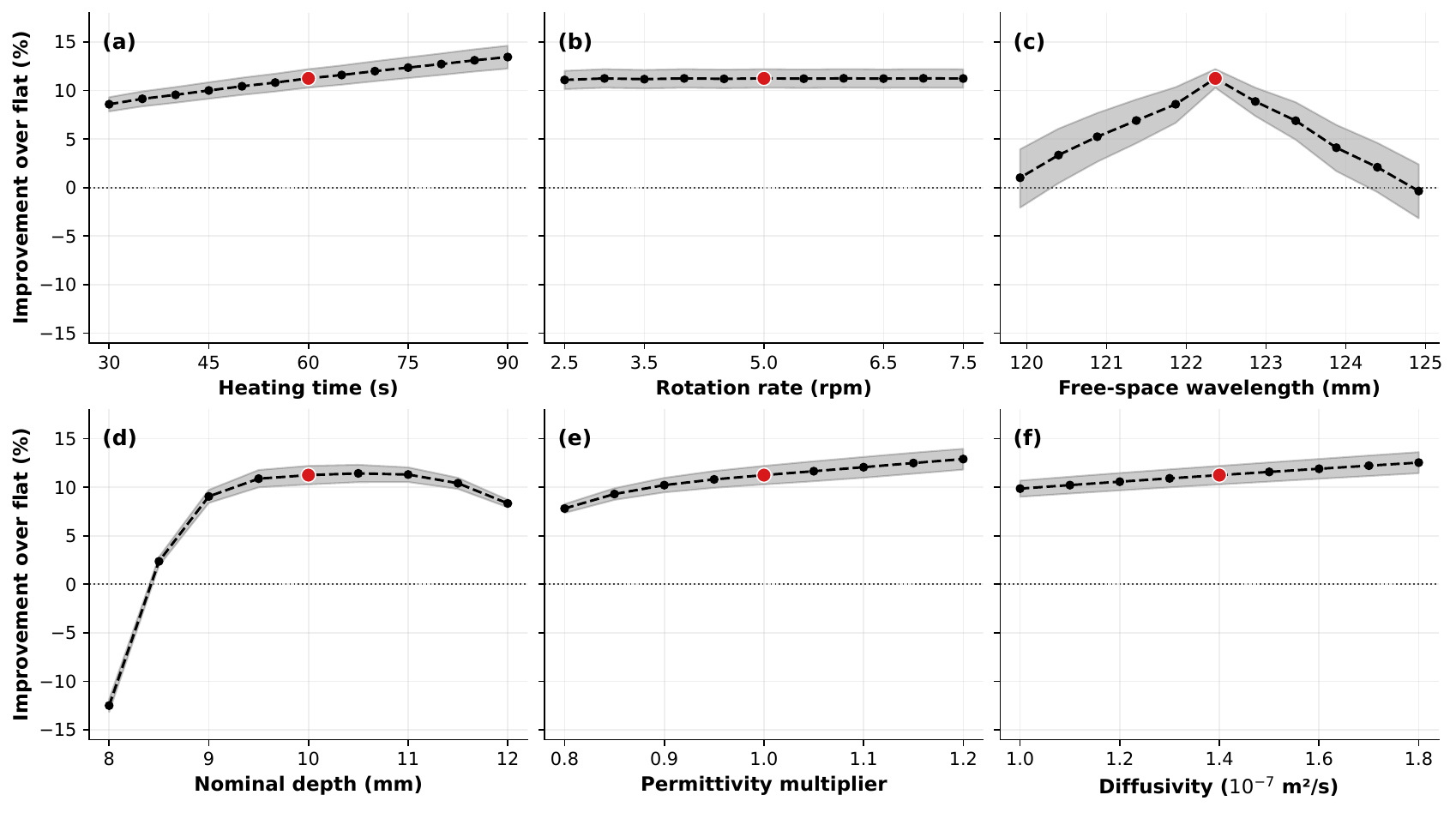}{1}{Mean improvement relative to flat across 186 fields. Red points mark baseline settings. Bands show pointwise 95\% field-bootstrap intervals. Wavelength varies through source frequency.}

Figure~\ref{fig:placement} presents the mean improvement in heating uniformity achieved by the optimized plate relative to the flat reference plate as a function of the distance between the food's centre of mass and the rotation axis for three circular portions with diameters of 80, 100, and 120~mm. By maintaining a consistent footprint shape, we isolated the influence of portion size and placement on the performance of the optimized geometry. When positioned at the centre of the plate, the three portions exhibited mean improvements of 6.361\%, 10.332\%, and 13.530\%, respectively. Increasing the displacement to 20~mm increased the corresponding improvements to 14.408\%, 16.570\%, and 15.816\%, respectively. Interestingly, the smallest portion exhibited the greatest sensitivity to placement, with an additional improvement of 8.047 percentage points, compared with 2.286 percentage points for the largest portion. The maximum observed improvements for the 80 and 100~mm portions were 16.755\% and 17.782\%, obtained at displacements of 32 and 28~mm, respectively. For the 120~mm portion, the maximum feasible displacement was limited to 20~mm by the boundary of the active region. These results indicate that the relative advantage of the optimized plate depends jointly on portion size and placement. While the largest portion benefited most from the optimized geometry when centred, the intermediate portion exhibited the greatest improvement at a displacement of 20~mm. As each comparison was conducted against the flat reference plate at an identical displacement, the position yielding the greatest relative improvement does not necessarily correspond to the position yielding the lowest absolute heating nonuniformity.

\fig{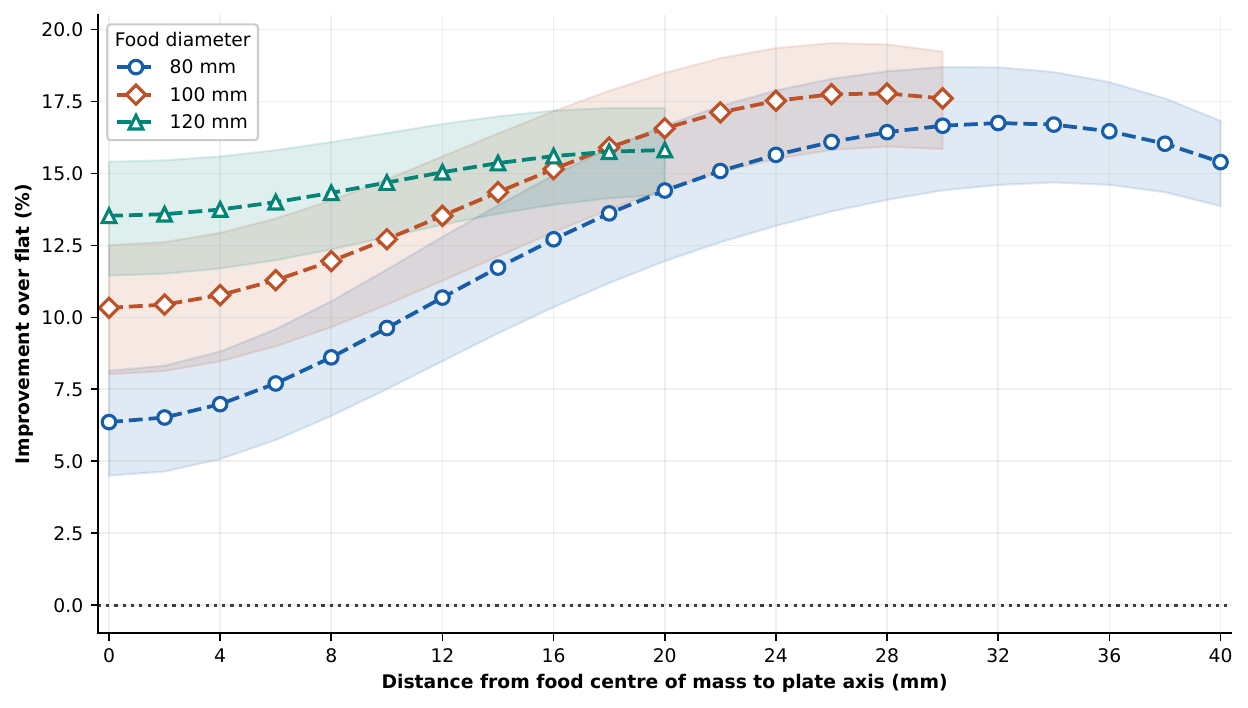}{1}{Mean reduction in nonuniformity relative to a flat plate at the same centre-of-mass distance. Bands show pointwise 95\% bootstrap intervals across 186 qualifying fields. Each curve ends where the flat-plate footprint reaches the active boundary.}

Table~\ref{tab:physical} presents the comparison between the numerical predictions and the physical experiments conducted using the optimized and flat reference plates across five domestic microwave ovens. The optimized plate achieved an average reduction in heating nonuniformity of 10.37\% experimentally, compared with the numerically predicted improvement of 11.25\%. Accordingly, the physical experiments
reproduced 92.17\% of the improvement predicted by the numerical model, corresponding to an absolute discrepancy of 0.88 percentage points. To quantify the agreement between the numerical and experimental results, we defined the reproduction ratio as \(\mathcal{R} = 100 \frac{J_{\mathrm{exp}}}{J_{\mathrm{num}}}\), where $J_{\mathrm{exp}}$ and $J_{\mathrm{num}}$ denote the mean experimental and numerically predicted improvements in heating uniformity, respectively, evaluated under comparable conditions. 

\begin{table}[htbp]
\centering
\caption{Comparison between numerical predictions and experimental
measurements of the heating performance of the optimized and flat
reference plates. Absolute discrepancies are calculated between the
numerical and experimental estimates.}
\label{tab:physical}
\small
\setlength{\tabcolsep}{5pt}
\renewcommand{\arraystretch}{1.2}

\begin{tabular}{lccc}
\toprule
\textbf{Outcome} &
\textbf{Numerical} &
\textbf{Experimental} &
\textbf{Discrepancy} \\
\midrule

\multicolumn{4}{l}{\textit{Heating uniformity}} \\
Nonuniformity $U$ (flat)
    & 0.354 & 0.367 & 0.013 \\
Nonuniformity $U$ (optimized)
    & 0.313 & 0.329 & 0.016 \\
Improvement (\%)
    & 11.250 & 10.370 & 0.880 pp \\
Reproduction ratio (\%)
    & \multicolumn{3}{c}{\textbf{92.178}} \\

\midrule
\multicolumn{4}{l}{\textit{Thermal performance}} \\
Mean temperature rise, flat (K)
    & 22.460 & 21.830 & 0.630 \\
Mean temperature rise, optimized (K)
    & 22.205 & 21.542 & 0.663 \\
Relative change (\%)
    & $-1.135$ & $-1.319$ & 0.184 pp \\
\addlinespace

Minimum temperature rise, flat (K)
    & 10.740 & 10.280 & 0.460 \\
Minimum temperature rise, optimized (K)
    & 12.080 & 11.460 & 0.620 \\
Relative change (\%)
    & 12.477 & 11.479 & 0.998 pp \\
\addlinespace

Maximum temperature rise, flat (K)
    & 35.820 & 35.140 & 0.680 \\
Maximum temperature rise, optimized (K)
    & 33.640 & 33.210 & 0.430 \\
Relative change (\%)
    & $-6.086$ & $-5.492$ & 0.594 pp \\

\bottomrule
\end{tabular}

\begin{minipage}{0.98\linewidth}
\footnotesize
\medskip
\textit{Note.} pp denotes percentage points. Relative changes are
calculated with respect to the flat reference plate. Heating
uniformity improvements are averaged across individual paired
observations and therefore may differ from the percentage change
calculated using the aggregated nonuniformity values. 
\end{minipage}
\end{table}

\section{Discussion}
In this study, we designed a radial plate for rotating portions and evaluated it under exposure patterns selected with a flat reference using a genetic algorithm and a microwave oven simulator. The obtained plate reduced, on average, the nonuniformity by 11.25\%. The analytic fields yielded a similar gain under the same heat-transfer assumptions. 

The physics of rotation helps explain this dependence. A material point samples different angles during a turn but stays at the same radius. The plate makes the food thinner near the axis and thicker in a surrounding ring (Fig.~\ref{fig:winner}). Whether this redistribution improves heating depends on how it changes both the mean rise and the largest local deviations. For equal food volumes, the shaped plate reduces $U$ precisely when
\(
 \langle v_p^2\rangle/\langle v_0^2\rangle <\left(\langle v_p\rangle/\langle v_0\rangle\right)^2
\).
The hottest regions contribute disproportionately to the second moment. Reducing a pronounced peak can therefore improve uniformity even if the mean rise falls. Raising the plate locally shortens the reflected path through the food by twice the height increment. For the nominal food, the corresponding phase shift per unit relief is $-2k_0\mathrm{Re}\sqrt{\epsilon_f}$, about $-0.747$ radians per millimetre, where $k_0$ is the free-space wavenumber. Depending on the starting phase, the same relief can suppress or reinforce a peak. An air gap beneath the food can also change this interference pattern \citep{R54,R47}.

Displacement brings a small portion over the recess, whereas a larger centred disk already spans several radii. This helps explain the stronger placement response of smaller portions (Fig.~\ref{fig:placement}). The largest advantage relative to a matched flat control need not coincide with the lowest absolute $U$. (Appendix B.6 details the matching.)

Placement can also change the field inside a real oven. \citet{new1} found that load position and shape affected operating frequencies and that edge heating could dominate the response of rotating gels. \citet{new7} observed orientation effects that depended on generator type. Our imposed fields omit feedback from the load, and the placement analysis uses the turn-averaged source. The observed peaks consequently provide candidate positions for physical tests.

Frequency changes can shift the cavity pattern \citep{new3}. Adaptive frequency control improved uniformity in a solid-state system \citep{new0}, and dual-source shifting reduced the additional benefit of rotation \citep{new4}. In our model, changing wavelength altered both the retained modes and layer reflections. Screening at 2.45~GHz favours that setting, so the peak in Fig.~\ref{fig:sensitivity} cannot establish an optimal operating frequency. The limited speed effect applies to continuous power. Pulsing could change angular exposure \citep{chen,R81,R09,R84,R80}. (Appendix G explains the fixed-field comparison.)

The geometry of the food also influences the effectiveness of the optimized plate. As demonstrated in Fig.~\ref{fig:change}, the proportion of the food's surface area exhibiting improved heating uniformity does not necessarily correspond to the magnitude of the overall improvement in $U$. This distinction arises because the spatial analysis considers only the occupied area at mid-depth, whereas $U$ accounts for both the magnitude and spatial distribution of temperature deviations throughout the entire food volume. Previous experimental studies similarly demonstrated that agar slabs heated more uniformly than cylindrical or spherical samples under pulsed microwave exposure \citep{new6}, while other studies identified the aspect ratio and dielectric properties of food as important determinants of microwave thawing performance \citep{new8}. By maintaining identical material properties and electromagnetic exposure across the three investigated food geometries, our numerical analysis isolated the contribution of food geometry to heating uniformity.

Another important observation is that improved heating uniformity does not necessarily require an increase in the average temperature of the food. For instance, the optimized plate increased the minimum mid-depth temperature rise of the pretzel from 0.945 to 1.373~K, despite a reduction in the volume-averaged temperature rise from 2.986 to 2.886~K. This finding is consistent with previous studies demonstrating that greater heating uniformity can be accompanied by a reduction in the overall heating rate \citep{new2}. Previous research has also demonstrated that thermally conductive films can reduce temperature gradients during microwave heating \citep{new11}. However, several additional physical mechanisms, including thermal conduction through the plate, moisture migration, and temperature-dependent changes in the thermal and dielectric properties of food, were excluded from our numerical model and may influence the experimentally observed heating patterns \citep{R10,R78,R71,R67,R22,R27,pine,R23,R55,R68}.

Furthermore, thermal redistribution continues after microwave exposure has ended \citep{new12}, while variations in food preparation and heating conditions can introduce additional spatial temperature differences in domestic microwave ovens \citep{new10}. Consequently, evaluating heating uniformity exclusively through $U$ may provide an incomplete assessment of the practical effectiveness of the optimized plate. Recording the minimum, maximum, and mean temperatures alongside $U$ allows us to determine whether the observed improvement in uniformity is associated with increased heating of the coolest regions, reduced overheating of the warmest regions, or a combination of both. Measuring these quantities at predefined intervals following microwave exposure further allows us to distinguish the immediate heating response from subsequent thermal redistribution (Appendix F provides the paired experimental endpoints and temperature measurement protocol).

\section{Conclusions}
From an applicative perspective, the proposed approach is particularly relevant to the design of microwaveable packaging, ready-to-eat meals, and reusable food containers, where portion size, food composition, and nominal fill depth can be controlled during production. In these settings, manufacturers could optimize the geometry of the container for a predefined family of products and evaluate its performance across representative microwave appliances before commercial deployment. This approach would eliminate the need for consumers to perform a preliminary heating cycle to determine the suitability of the plate. Moreover, the relatively small geometric modifications required by the optimized design suggest that such surfaces could potentially be incorporated into existing manufacturing processes without requiring substantial changes to conventional container dimensions. Applications in domestic dinnerware are also conceivable, provided that future designs demonstrate sufficient robustness to variations in food placement, portion size, composition, and appliance operating conditions.

This study is not without limitations. First, the numerical model assumes perfect contact between the food and the plate, constant thermal and dielectric properties, and negligible lateral heat transfer between neighbouring food columns. In practice, irregular food surfaces, moisture migration, temperature-dependent material properties, and air gaps between the food and the plate may alter both electromagnetic energy deposition and subsequent heat redistribution. Second, the model employs a prescribed incident electromagnetic field, thereby neglecting the feedback of the food and plate geometry on the electromagnetic field within the microwave cavity. Third, although the physical experiments support the numerical predictions, the investigated appliances, food types, and operating conditions represent only a limited subset of possible domestic reheating scenarios. Most importantly, the sensitivity analysis demonstrated that the optimized geometry does not universally improve heating uniformity. Under certain combinations of food thickness and electromagnetic exposure, the optimized plate resulted in less uniform heating than the conventional flat plate. Consequently, the reported experimental agreement should be interpreted within the investigated range of operating conditions.

Future research should extend the proposed framework by incorporating fully coupled three-dimensional electromagnetic, thermal, and moisture transport models, alongside experimentally measured temperature-dependent material properties. Such extensions would allow the optimization process to account for more complex food geometries, heterogeneous compositions, and imperfect contact between the food and the plate. Another promising direction involves multi-objective optimization, in which heating uniformity, energy consumption, reheating duration, minimum food temperature, and manufacturing constraints are considered simultaneously. In addition, developing a small collection of optimized plate geometries tailored to different food categories and microwave characteristics may provide a practical alternative to searching for a single universally optimal design. Further experimental investigations should also examine whether the observed improvements persist when both plates are evaluated at an identical mean temperature rise.

Taken jointly, our findings demonstrate that the geometry of dinnerware provides an additional design variable for improving microwave heating uniformity. The agreement between the numerical predictions and physical experiments highlights the potential of computational optimization to translate relatively small geometric modifications into measurable improvements in thermal performance. By exploiting the interaction between electromagnetic exposure, food thickness, and rotational motion, the proposed approach offers a passive means of improving reheating uniformity without modifying the microwave appliance itself. Ultimately, improving the way yesterday's dinner is reheated may depend, at least in part, on the shape of the plate on which it is served.

\section*{Declarations}
\subsection*{Data and code availability}
The code and data produced as part of this study are publicaly avalible at: \url{https://github.com/teddy4445/microwave_plate_uniform_heat}

\subsection*{Acknowledgments}
The author thanks Dr. Meirav Har Even for proposing the research idea of redesigning a plate to improve microwave reheating.

\subsection*{Funding}
This research received no funding.

\subsection*{Declaration of competing interest}
The author declares no competing interests.

\subsection*{Declaration of generative AI use}
During preparation of this manuscript, the author used ChatGPT (OpenAI) to assist with literature organization, drafting, computational implementation, and figure generation.

\bibliographystyle{elsarticle-harv}
\bibliography{bilbo}

\begin{thebibliography}{110}
\expandafter\ifx\csname natexlab\endcsname\relax\def\natexlab#1{#1}\fi
\providecommand{\url}[1]{\texttt{#1}}
\providecommand{\href}[2]{#2}
\providecommand{\path}[1]{#1}
\providecommand{\DOIprefix}{doi:}
\providecommand{\ArXivprefix}{arXiv:}
\providecommand{\URLprefix}{URL: }
\providecommand{\Pubmedprefix}{pmid:}
\providecommand{\doi}[1]{\href{http://dx.doi.org/#1}{\path{#1}}}
\providecommand{\Pubmed}[1]{\href{pmid:#1}{\path{#1}}}
\providecommand{\bibinfo}[2]{#2}
\ifx\xfnm\relax \def\xfnm[#1]{\unskip,\space#1}\fi
%Type = Article
\bibitem[{Ahmed et~al.(1974)Ahmed, Natarajan and Rao}]{dct74}
\bibinfo{author}{Ahmed, N.}, \bibinfo{author}{Natarajan, T.}, \bibinfo{author}{Rao, K.R.}, \bibinfo{year}{1974}.
\newblock \bibinfo{title}{Discrete cosine transform}.
\newblock \bibinfo{journal}{IEEE Transactions on Computers} \bibinfo{volume}{C-23}, \bibinfo{pages}{90--93}.
\newblock \DOIprefix\doi{10.1109/T-C.1974.223784}.
%Type = Article
\bibitem[{Ahn et~al.(2020)Ahn, Jeong, Lim and Lee}]{R00}
\bibinfo{author}{Ahn, S.H.}, \bibinfo{author}{Jeong, C.H.}, \bibinfo{author}{Lim, D.M.}, \bibinfo{author}{Lee, W.S.}, \bibinfo{year}{2020}.
\newblock \bibinfo{title}{{Kilowatt-Level Power-Controlled Microwave Applicator With Multiple Slotted Waveguides for Improving Heating Uniformity}}.
\newblock \bibinfo{journal}{IEEE Transactions on Microwave Theory and Techniques} \bibinfo{volume}{68}, \bibinfo{pages}{2867--2875}.
\newblock \DOIprefix\doi{10.1109/tmtt.2020.2977645}.
%Type = Techreport
\bibitem[{{Bambu Lab}()}]{bambuPC}
\bibinfo{author}{{Bambu Lab}}, .
\newblock \bibinfo{title}{{Bambu Filament: PC (Polycarbonate) Technical Data Sheet}}.
\newblock \bibinfo{type}{Technical Data Sheet} \bibinfo{number}{Version 2.0}. Bambu Lab.
\newblock \URLprefix \url{https://shop.go3d.sk/wp-content/uploads/2024/01/Bambu-PC_Technical-Data-Sheet.pdf}. \bibinfo{note}{accessed 28 December 2026}.
%Type = Misc
\bibitem[{{Bambu Lab}(2025)}]{bambu2025p2s}
\bibinfo{author}{{Bambu Lab}}, \bibinfo{year}{2025}.
\newblock \bibinfo{title}{The icon redefined: Meet the {P2S} -- a completely reengineered version of the ultra-productive {P1} series}.
\newblock \bibinfo{howpublished}{Bambu Lab}.
\newblock \URLprefix \url{https://blog.bambulab.com/the-icon-redefined-meet-the-p2s-a-completely-reengineered-version-of-the-ultra-productive-p1-series/}. \bibinfo{note}{accessed 28 December 2026}.
%Type = Article
\bibitem[{Basak(2022)}]{R02}
\bibinfo{author}{Basak, T.}, \bibinfo{year}{2022}.
\newblock \bibinfo{title}{{Role of shapes (smooth surface and edges) for uniform and targeted heating objectives of a model dielectric material incident with microwave irradiation}}.
\newblock \bibinfo{journal}{International Journal of Heat and Mass Transfer} \bibinfo{volume}{184}, \bibinfo{pages}{122139}.
\newblock \DOIprefix\doi{10.1016/j.ijheatmasstransfer.2021.122139}.
%Type = Article
\bibitem[{Basak et~al.(2006)Basak, Aparna, Meenakshi and Balakrishnan}]{R03}
\bibinfo{author}{Basak, T.}, \bibinfo{author}{Aparna, K.}, \bibinfo{author}{Meenakshi, A.}, \bibinfo{author}{Balakrishnan, A.}, \bibinfo{year}{2006}.
\newblock \bibinfo{title}{{Effect of ceramic supports on microwave processing of porous food samples}}.
\newblock \bibinfo{journal}{International Journal of Heat and Mass Transfer} \bibinfo{volume}{49}, \bibinfo{pages}{4325--4339}.
\newblock \DOIprefix\doi{10.1016/j.ijheatmasstransfer.2006.05.012}.
%Type = Article
\bibitem[{Basak and Meenakshi(2006)}]{R04}
\bibinfo{author}{Basak, T.}, \bibinfo{author}{Meenakshi, A.}, \bibinfo{year}{2006}.
\newblock \bibinfo{title}{{Influence of ceramic supports on microwave heating for composite dielectric food slabs}}.
\newblock \bibinfo{journal}{AIChE Journal} \bibinfo{volume}{52}, \bibinfo{pages}{1995--2007}.
\newblock \DOIprefix\doi{10.1002/aic.10804}.
%Type = Article
\bibitem[{Basak and Priya(2005)}]{R05}
\bibinfo{author}{Basak, T.}, \bibinfo{author}{Priya, A.S.}, \bibinfo{year}{2005}.
\newblock \bibinfo{title}{{Role of ceramic supports on microwave heating of materials}}.
\newblock \bibinfo{journal}{Journal of Applied Physics} \bibinfo{volume}{97}, \bibinfo{pages}{083537}.
\newblock \DOIprefix\doi{10.1063/1.1871356}.
%Type = Article
\bibitem[{Bhattacharya and Basak(2017)}]{R57}
\bibinfo{author}{Bhattacharya, M.}, \bibinfo{author}{Basak, T.}, \bibinfo{year}{2017}.
\newblock \bibinfo{title}{{A comprehensive analysis on the effect of shape on the microwave heating dynamics of food materials}}.
\newblock \bibinfo{journal}{Innovative Food Science \& Emerging Technologies} \bibinfo{volume}{39}, \bibinfo{pages}{247--266}.
\newblock \DOIprefix\doi{10.1016/j.ifset.2016.12.002}.
%Type = Article
\bibitem[{Bhattacharya and Basak(2020)}]{R06}
\bibinfo{author}{Bhattacharya, M.}, \bibinfo{author}{Basak, T.}, \bibinfo{year}{2020}.
\newblock \bibinfo{title}{{A Galerkin finite element based analysis on the microwave heating characteristics of lossy samples in the presence of low and high lossy containers}}.
\newblock \bibinfo{journal}{International Journal of Heat and Mass Transfer} \bibinfo{volume}{153}, \bibinfo{pages}{119544}.
\newblock \DOIprefix\doi{10.1016/j.ijheatmasstransfer.2020.119544}.
%Type = Article
\bibitem[{Bhattacharya and Basak(2023)}]{R07}
\bibinfo{author}{Bhattacharya, M.}, \bibinfo{author}{Basak, T.}, \bibinfo{year}{2023}.
\newblock \bibinfo{title}{{Can the container-dielectrics control heating patterns for microwave assisted material processing? A finite element based introspection}}.
\newblock \bibinfo{journal}{International Journal of Heat and Mass Transfer} \bibinfo{volume}{205}, \bibinfo{pages}{123684}.
\newblock \DOIprefix\doi{10.1016/j.ijheatmasstransfer.2022.123684}.
%Type = Article
\bibitem[{Bhattacharya et~al.(2017)Bhattacharya, Punathil and Basak}]{R08}
\bibinfo{author}{Bhattacharya, M.}, \bibinfo{author}{Punathil, L.}, \bibinfo{author}{Basak, T.}, \bibinfo{year}{2017}.
\newblock \bibinfo{title}{{A theoretical analysis on the effect of containers on the microwave heating of materials}}.
\newblock \bibinfo{journal}{International Communications in Heat and Mass Transfer} \bibinfo{volume}{82}, \bibinfo{pages}{145--153}.
\newblock \DOIprefix\doi{10.1016/j.icheatmasstransfer.2017.02.010}.
%Type = Article
\bibitem[{Blickle and Thiele(1996)}]{select96}
\bibinfo{author}{Blickle, T.}, \bibinfo{author}{Thiele, L.}, \bibinfo{year}{1996}.
\newblock \bibinfo{title}{A comparison of selection schemes used in evolutionary algorithms}.
\newblock \bibinfo{journal}{Evolutionary Computation} \bibinfo{volume}{4}, \bibinfo{pages}{361--394}.
\newblock \DOIprefix\doi{10.1162/evco.1996.4.4.361}.
%Type = Article
\bibitem[{de~Boor(1972)}]{splines}
\bibinfo{author}{de~Boor, C.}, \bibinfo{year}{1972}.
\newblock \bibinfo{title}{{On calculating with B-splines}}.
\newblock \bibinfo{journal}{Journal of Approximation Theory} \bibinfo{volume}{6}, \bibinfo{pages}{50--62}.
\newblock \DOIprefix\doi{10.1016/0021-9045(72)90080-9}.
%Type = Article
\bibitem[{Bows(1999)}]{new3}
\bibinfo{author}{Bows, J.R.}, \bibinfo{year}{1999}.
\newblock \bibinfo{title}{{Variable frequency microwave heating of food}}.
\newblock \bibinfo{journal}{Journal of Microwave Power and Electromagnetic Energy} \bibinfo{volume}{34}, \bibinfo{pages}{227--238}.
\newblock \DOIprefix\doi{10.1080/08327823.1999.11688410}.
%Type = Article
\bibitem[{Brent(1971)}]{brent71}
\bibinfo{author}{Brent, R.P.}, \bibinfo{year}{1971}.
\newblock \bibinfo{title}{An algorithm with guaranteed convergence for finding a zero of a function}.
\newblock \bibinfo{journal}{The Computer Journal} \bibinfo{volume}{14}, \bibinfo{pages}{422--425}.
\newblock \DOIprefix\doi{10.1093/comjnl/14.4.422}.
%Type = Article
\bibitem[{Byrd et~al.(1995)Byrd, Lu, Nocedal and Zhu}]{lb95}
\bibinfo{author}{Byrd, R.H.}, \bibinfo{author}{Lu, P.}, \bibinfo{author}{Nocedal, J.}, \bibinfo{author}{Zhu, C.}, \bibinfo{year}{1995}.
\newblock \bibinfo{title}{A limited memory algorithm for bound constrained optimization}.
\newblock \bibinfo{journal}{SIAM Journal on Scientific Computing} \bibinfo{volume}{16}, \bibinfo{pages}{1190--1208}.
\newblock \DOIprefix\doi{10.1137/0916069}.
%Type = Misc
\bibitem[{Byrnes(2016)}]{byrnes}
\bibinfo{author}{Byrnes, S.J.}, \bibinfo{year}{2016}.
\newblock \bibinfo{title}{Multilayer optical calculations}.
\newblock \bibinfo{howpublished}{arXiv:1603.02720, \url{https://arxiv.org/abs/1603.02720}}.
%Type = Article
\bibitem[{Campa{\~n}one and Zaritzky(2010)}]{turn12}
\bibinfo{author}{Campa{\~n}one, L.A.}, \bibinfo{author}{Zaritzky, N.E.}, \bibinfo{year}{2010}.
\newblock \bibinfo{title}{Mathematical modeling and simulation of microwave thawing of large solid foods under different operating conditions}.
\newblock \bibinfo{journal}{Food and Bioprocess Technology} \bibinfo{volume}{3}, \bibinfo{pages}{813--825}.
\newblock \DOIprefix\doi{10.1007/s11947-009-0249-0}.
%Type = Article
\bibitem[{Cao et~al.(2019)Cao, Fan, Jiao, Huang, Zhao, Yan, Zhou, Zhang, Ye and Zhang}]{R58}
\bibinfo{author}{Cao, H.}, \bibinfo{author}{Fan, D.}, \bibinfo{author}{Jiao, X.}, \bibinfo{author}{Huang, J.}, \bibinfo{author}{Zhao, J.}, \bibinfo{author}{Yan, B.}, \bibinfo{author}{Zhou, W.}, \bibinfo{author}{Zhang, W.}, \bibinfo{author}{Ye, W.}, \bibinfo{author}{Zhang, H.}, \bibinfo{year}{2019}.
\newblock \bibinfo{title}{{Importance of thickness in electromagnetic properties and gel characteristics of surimi during microwave heating}}.
\newblock \bibinfo{journal}{Journal of Food Engineering} \bibinfo{volume}{248}, \bibinfo{pages}{80--88}.
\newblock \DOIprefix\doi{10.1016/j.jfoodeng.2019.01.003}.
%Type = Article
\bibitem[{Cawley and Talbot(2010)}]{cawley10}
\bibinfo{author}{Cawley, G.C.}, \bibinfo{author}{Talbot, N.L.C.}, \bibinfo{year}{2010}.
\newblock \bibinfo{title}{On over-fitting in model selection and subsequent selection bias in performance evaluation}.
\newblock \bibinfo{journal}{Journal of Machine Learning Research} \bibinfo{volume}{11}, \bibinfo{pages}{2079--2107}.
\newblock \URLprefix \url{https://jmlr.org/papers/v11/cawley10a.html}.
%Type = Article
\bibitem[{Chamchong and Datta(1999)}]{new8}
\bibinfo{author}{Chamchong, M.}, \bibinfo{author}{Datta, A.K.}, \bibinfo{year}{1999}.
\newblock \bibinfo{title}{{Thawing of foods in a microwave oven: II. Effect of load geometry and dielectric properties}}.
\newblock \bibinfo{journal}{Journal of Microwave Power and Electromagnetic Energy} \bibinfo{volume}{34}, \bibinfo{pages}{22--32}.
\newblock \DOIprefix\doi{10.1080/08327823.1999.11688385}.
%Type = Article
\bibitem[{Chen et~al.(2017)Chen, Warning, Datta and Chen}]{R60}
\bibinfo{author}{Chen, F.}, \bibinfo{author}{Warning, A.D.}, \bibinfo{author}{Datta, A.K.}, \bibinfo{author}{Chen, X.}, \bibinfo{year}{2017}.
\newblock \bibinfo{title}{{Susceptors in microwave cavity heating: Modeling and experimentation with a frozen pie}}.
\newblock \bibinfo{journal}{Journal of Food Engineering} \bibinfo{volume}{195}, \bibinfo{pages}{191--205}.
\newblock \DOIprefix\doi{10.1016/j.jfoodeng.2016.09.018}.
%Type = Article
\bibitem[{Chen et~al.(2023)Chen, Gu, Zhu and Yang}]{R09}
\bibinfo{author}{Chen, H.}, \bibinfo{author}{Gu, H.}, \bibinfo{author}{Zhu, H.}, \bibinfo{author}{Yang, Y.}, \bibinfo{year}{2023}.
\newblock \bibinfo{title}{{Multi-Physics Field Computation for Microwave Heating of Multi-Mobile Components Based on Transformation Optics and Implicit Function}}.
\newblock \bibinfo{journal}{Applied Sciences} \bibinfo{volume}{14}, \bibinfo{pages}{58}.
\newblock \DOIprefix\doi{10.3390/app14010058}.
%Type = Article
\bibitem[{Chen et~al.(2008)Chen, Tang and Liu}]{chen}
\bibinfo{author}{Chen, H.}, \bibinfo{author}{Tang, J.}, \bibinfo{author}{Liu, F.}, \bibinfo{year}{2008}.
\newblock \bibinfo{title}{{Simulation model for moving food packages in microwave heating processes using conformal FDTD method}}.
\newblock \bibinfo{journal}{Journal of Food Engineering} \bibinfo{volume}{88}, \bibinfo{pages}{294--305}.
\newblock \DOIprefix\doi{10.1016/j.jfoodeng.2008.02.020}.
%Type = Article
\bibitem[{Chen et~al.(2016)Chen, Lentz, Pesheck, Guru, Jones, Li and Subbiah}]{R59}
\bibinfo{author}{Chen, J.}, \bibinfo{author}{Lentz, R.}, \bibinfo{author}{Pesheck, P.}, \bibinfo{author}{Guru, A.}, \bibinfo{author}{Jones, D.}, \bibinfo{author}{Li, Y.}, \bibinfo{author}{Subbiah, J.}, \bibinfo{year}{2016}.
\newblock \bibinfo{title}{{Determination of thickness of microwaveable multicompartment meals using dielectric, thermal, and physical properties}}.
\newblock \bibinfo{journal}{Journal of Food Engineering} \bibinfo{volume}{189}, \bibinfo{pages}{17--28}.
\newblock \DOIprefix\doi{10.1016/j.jfoodeng.2016.05.016}.
%Type = Article
\bibitem[{Chen et~al.(2014)Chen, Pitchai, Birla, Negahban, Jones and Subbiah}]{R10}
\bibinfo{author}{Chen, J.}, \bibinfo{author}{Pitchai, K.}, \bibinfo{author}{Birla, S.}, \bibinfo{author}{Negahban, M.}, \bibinfo{author}{Jones, D.}, \bibinfo{author}{Subbiah, J.}, \bibinfo{year}{2014}.
\newblock \bibinfo{title}{{Heat and Mass Transport during Microwave Heating of Mashed Potato in Domestic Oven: Model Development, Validation, and Sensitivity Analysis}}.
\newblock \bibinfo{journal}{Journal of Food Science} \bibinfo{volume}{79}.
\newblock \DOIprefix\doi{10.1111/1750-3841.12636}.
%Type = Misc
\bibitem[{{Consumer Reports}(2025)}]{owner}
\bibinfo{author}{{Consumer Reports}}, \bibinfo{year}{2025}.
\newblock \bibinfo{title}{{Most and Least Reliable Microwave Brands}}.
\newblock \URLprefix \url{https://www.consumerreports.org/microwave-ovens/most-and-least-reliable-microwaves/}.
%Type = Article
\bibitem[{Cooley and Tukey(1965)}]{fft65}
\bibinfo{author}{Cooley, J.W.}, \bibinfo{author}{Tukey, J.W.}, \bibinfo{year}{1965}.
\newblock \bibinfo{title}{An algorithm for the machine calculation of complex {Fourier} series}.
\newblock \bibinfo{journal}{Mathematics of Computation} \bibinfo{volume}{19}, \bibinfo{pages}{297--301}.
\newblock \DOIprefix\doi{10.1090/S0025-5718-1965-0178586-1}.
%Type = Article
\bibitem[{Deng et~al.(2024)Deng, Li, Qiu, Li, Tao and Jin}]{deng}
\bibinfo{author}{Deng, A.}, \bibinfo{author}{Li, X.}, \bibinfo{author}{Qiu, W.}, \bibinfo{author}{Li, L.}, \bibinfo{author}{Tao, N.}, \bibinfo{author}{Jin, Y.}, \bibinfo{year}{2024}.
\newblock \bibinfo{title}{{Geometry optimization of microwavable food to improve heating uniformity}}.
\newblock \bibinfo{journal}{Journal of Food Engineering} \bibinfo{volume}{369}, \bibinfo{pages}{111945}.
\newblock \DOIprefix\doi{10.1016/j.jfoodeng.2024.111945}.
%Type = Article
\bibitem[{Dominguez-Tortajada et~al.(2007)Dominguez-Tortajada, Monzo-Cabrera and Diaz-Morcillo}]{R14}
\bibinfo{author}{Dominguez-Tortajada, E.}, \bibinfo{author}{Monzo-Cabrera, J.}, \bibinfo{author}{Diaz-Morcillo, A.}, \bibinfo{year}{2007}.
\newblock \bibinfo{title}{{Uniform Electric Field Distribution in Microwave Heating Applicators by Means of Genetic Algorithms Optimization of Dielectric Multilayer Structures}}.
\newblock \bibinfo{journal}{IEEE Transactions on Microwave Theory and Techniques} \bibinfo{volume}{55}, \bibinfo{pages}{85--91}.
\newblock \DOIprefix\doi{10.1109/tmtt.2006.886913}.
%Type = Article
\bibitem[{Efron(1979)}]{boot79}
\bibinfo{author}{Efron, B.}, \bibinfo{year}{1979}.
\newblock \bibinfo{title}{Bootstrap methods: Another look at the jackknife}.
\newblock \bibinfo{journal}{Annals of Statistics} \bibinfo{volume}{7}, \bibinfo{pages}{1--26}.
\newblock \DOIprefix\doi{10.1214/aos/1176344552}.
%Type = Article
\bibitem[{Farag et~al.(2012)Farag, Sobhy, Akyel, Doucet and Chaouki}]{R16}
\bibinfo{author}{Farag, S.}, \bibinfo{author}{Sobhy, A.}, \bibinfo{author}{Akyel, C.}, \bibinfo{author}{Doucet, J.}, \bibinfo{author}{Chaouki, J.}, \bibinfo{year}{2012}.
\newblock \bibinfo{title}{{Temperature profile prediction within selected materials heated by microwaves at 2.45GHz}}.
\newblock \bibinfo{journal}{Applied Thermal Engineering} \bibinfo{volume}{36}, \bibinfo{pages}{360--369}.
\newblock \DOIprefix\doi{10.1016/j.applthermaleng.2011.10.049}.
%Type = Article
\bibitem[{Garcia-Banos et~al.(2022)Garcia-Banos, Plaza-Gonzalez, Sanchez, Steger, Feigl, Penaranda-Foix and Catala-Civera}]{R17}
\bibinfo{author}{Garcia-Banos, B.}, \bibinfo{author}{Plaza-Gonzalez, P.}, \bibinfo{author}{Sanchez, J.}, \bibinfo{author}{Steger, S.}, \bibinfo{author}{Feigl, A.}, \bibinfo{author}{Penaranda-Foix, F.}, \bibinfo{author}{Catala-Civera, J.}, \bibinfo{year}{2022}.
\newblock \bibinfo{title}{{Focusing dielectric slabs for the optimization of heating patterns in single mode microwave applicators}}.
\newblock \bibinfo{journal}{Applied Thermal Engineering} \bibinfo{volume}{201}, \bibinfo{pages}{117845}.
\newblock \DOIprefix\doi{10.1016/j.applthermaleng.2021.117845}.
%Type = Article
\bibitem[{Geedipalli et~al.(2007)Geedipalli, Rakesh and Datta}]{R62}
\bibinfo{author}{Geedipalli, S.}, \bibinfo{author}{Rakesh, V.}, \bibinfo{author}{Datta, A.}, \bibinfo{year}{2007}.
\newblock \bibinfo{title}{{Modeling the heating uniformity contributed by a rotating turntable in microwave ovens}}.
\newblock \bibinfo{journal}{Journal of Food Engineering} \bibinfo{volume}{82}, \bibinfo{pages}{359--368}.
\newblock \DOIprefix\doi{10.1016/j.jfoodeng.2007.02.050}.
%Type = Article
\bibitem[{Ghimire et~al.(2025)Ghimire, Morgan, Fathy, Gan and Chen}]{ghimire2025comprehensive}
\bibinfo{author}{Ghimire, A.}, \bibinfo{author}{Morgan, M.T.}, \bibinfo{author}{Fathy, A.E.}, \bibinfo{author}{Gan, H.}, \bibinfo{author}{Chen, J.}, \bibinfo{year}{2025}.
\newblock \bibinfo{title}{Comprehensive evaluation of microwave reheating performance using predictive complementary relative phase shifting strategy in a solid-state system}.
\newblock \bibinfo{journal}{Innovative Food Science \& Emerging Technologies} \bibinfo{volume}{104}, \bibinfo{pages}{104113}.
\newblock \URLprefix \url{https://doi.org/10.1016/j.ifset.2025.104113}, \DOIprefix\doi{10.1016/j.ifset.2025.104113}.
%Type = Article
\bibitem[{Golub and Welsch(1969)}]{quad69}
\bibinfo{author}{Golub, G.H.}, \bibinfo{author}{Welsch, J.H.}, \bibinfo{year}{1969}.
\newblock \bibinfo{title}{Calculation of {Gauss} quadrature rules}.
\newblock \bibinfo{journal}{Mathematics of Computation} \bibinfo{volume}{23}, \bibinfo{pages}{221--230}.
\newblock \DOIprefix\doi{10.2307/2004418}.
%Type = Article
\bibitem[{Gulati and Datta(2013)}]{R19}
\bibinfo{author}{Gulati, T.}, \bibinfo{author}{Datta, A.K.}, \bibinfo{year}{2013}.
\newblock \bibinfo{title}{{Enabling computer-aided food process engineering: Property estimation equations for transport phenomena-based models}}.
\newblock \bibinfo{journal}{Journal of Food Engineering} \bibinfo{volume}{116}, \bibinfo{pages}{483--504}.
\newblock \DOIprefix\doi{10.1016/j.jfoodeng.2012.12.016}.
%Type = Article
\bibitem[{Harris et~al.(2020)Harris, Millman, van~der Walt, Gommers, Virtanen, Cournapeau, Wieser, Taylor, Berg, Smith, Kern, Picus et~al.}]{numpy}
\bibinfo{author}{Harris, C.R.}, \bibinfo{author}{Millman, K.J.}, \bibinfo{author}{van~der Walt, S.J.}, \bibinfo{author}{Gommers, R.}, \bibinfo{author}{Virtanen, P.}, \bibinfo{author}{Cournapeau, D.}, \bibinfo{author}{Wieser, E.}, \bibinfo{author}{Taylor, J.}, \bibinfo{author}{Berg, S.}, \bibinfo{author}{Smith, N.J.}, \bibinfo{author}{Kern, R.}, \bibinfo{author}{Picus, M.}, et~al., \bibinfo{year}{2020}.
\newblock \bibinfo{title}{{Array programming with NumPy}}.
\newblock \bibinfo{journal}{Nature} \bibinfo{volume}{585}, \bibinfo{pages}{357--362}.
\newblock \DOIprefix\doi{10.1038/s41586-020-2649-2}.
%Type = Article
\bibitem[{He et~al.(2020)He, Yang, Zhu, Li, Yao and Huang}]{R63}
\bibinfo{author}{He, J.}, \bibinfo{author}{Yang, Y.}, \bibinfo{author}{Zhu, H.}, \bibinfo{author}{Li, K.}, \bibinfo{author}{Yao, W.}, \bibinfo{author}{Huang, K.}, \bibinfo{year}{2020}.
\newblock \bibinfo{title}{{Microwave heating based on two rotary waveguides to improve efficiency and uniformity by gradient descent method}}.
\newblock \bibinfo{journal}{Applied Thermal Engineering} \bibinfo{volume}{178}, \bibinfo{pages}{115594}.
\newblock \DOIprefix\doi{10.1016/j.applthermaleng.2020.115594}.
%Type = Article
\bibitem[{Holland(1992)}]{holland}
\bibinfo{author}{Holland, J.H.}, \bibinfo{year}{1992}.
\newblock \bibinfo{title}{{Genetic Algorithms}}.
\newblock \bibinfo{journal}{Scientific American} \bibinfo{volume}{267}, \bibinfo{pages}{66--72}.
\newblock \DOIprefix\doi{10.1038/scientificamerican0792-66}.
%Type = Article
\bibitem[{Hunter(2007)}]{matplot}
\bibinfo{author}{Hunter, J.D.}, \bibinfo{year}{2007}.
\newblock \bibinfo{title}{{Matplotlib: A 2D Graphics Environment}}.
\newblock \bibinfo{journal}{Computing in Science \& Engineering} \bibinfo{volume}{9}, \bibinfo{pages}{90--95}.
\newblock \DOIprefix\doi{10.1109/mcse.2007.55}.
%Type = Incollection
\bibitem[{James et~al.(2017)James, James and Purnell}]{james}
\bibinfo{author}{James, S.}, \bibinfo{author}{James, C.}, \bibinfo{author}{Purnell, G.}, \bibinfo{year}{2017}.
\newblock \bibinfo{title}{{The heating performance of domestic microwave ovens}}, in: \bibinfo{booktitle}{The Microwave Processing of Foods}. \bibinfo{publisher}{Elsevier}, pp. \bibinfo{pages}{300--326}.
\newblock \DOIprefix\doi{10.1016/b978-0-08-100528-6.00014-0}.
%Type = Article
\bibitem[{Joardder et~al.(2017)Joardder, Kumar and Karim}]{R23}
\bibinfo{author}{Joardder, M.U.}, \bibinfo{author}{Kumar, C.}, \bibinfo{author}{Karim, M.}, \bibinfo{year}{2017}.
\newblock \bibinfo{title}{{Multiphase transfer model for intermittent microwave-convective drying of food: Considering shrinkage and pore evolution}}.
\newblock \bibinfo{journal}{International Journal of Multiphase Flow} \bibinfo{volume}{95}, \bibinfo{pages}{101--119}.
\newblock \DOIprefix\doi{10.1016/j.ijmultiphaseflow.2017.03.018}.
%Type = Article
\bibitem[{Joardder and Karim(2025)}]{R22}
\bibinfo{author}{Joardder, M.U.H.}, \bibinfo{author}{Karim, M.A.}, \bibinfo{year}{2025}.
\newblock \bibinfo{title}{{Toward Uniform Microwave Heating in Food Drying: Principles, Technologies, and Emerging Trends}}.
\newblock \bibinfo{journal}{Food Engineering Reviews} \bibinfo{volume}{17}, \bibinfo{pages}{946--965}.
\newblock \DOIprefix\doi{10.1007/s12393-025-09426-5}.
%Type = Article
\bibitem[{Kalinke et~al.(2022)Kalinke, Kubbutat, Taghian~Dinani, Ambros, Ozcelik and Kulozik}]{measure}
\bibinfo{author}{Kalinke, I.}, \bibinfo{author}{Kubbutat, P.}, \bibinfo{author}{Taghian~Dinani, S.}, \bibinfo{author}{Ambros, S.}, \bibinfo{author}{Ozcelik, M.}, \bibinfo{author}{Kulozik, U.}, \bibinfo{year}{2022}.
\newblock \bibinfo{title}{{Critical assessment of methods for measurement of temperature profiles and heat load history in microwave heating processes---A review}}.
\newblock \bibinfo{journal}{Comprehensive Reviews in Food Science and Food Safety} \bibinfo{volume}{21}, \bibinfo{pages}{2118--2148}.
\newblock \DOIprefix\doi{10.1111/1541-4337.12940}.
%Type = Article
\bibitem[{Kalinke et~al.(2024)Kalinke, Pusl and Kulozik}]{shift}
\bibinfo{author}{Kalinke, I.}, \bibinfo{author}{Pusl, F.}, \bibinfo{author}{Kulozik, U.}, \bibinfo{year}{2024}.
\newblock \bibinfo{title}{{Enhancing uniformity and energy efficiency of microwave heating for different cavity loads: Frequency-shifting strategies using feedback signals from solid-state microwave generators}}.
\newblock \bibinfo{journal}{Innovative Food Science \& Emerging Technologies} \bibinfo{volume}{97}, \bibinfo{pages}{103814}.
\newblock \DOIprefix\doi{10.1016/j.ifset.2024.103814}.
%Type = Article
\bibitem[{Kleywegt et~al.(2002)Kleywegt, Shapiro and Homem-de Mello}]{shapiro}
\bibinfo{author}{Kleywegt, A.J.}, \bibinfo{author}{Shapiro, A.}, \bibinfo{author}{Homem-de Mello, T.}, \bibinfo{year}{2002}.
\newblock \bibinfo{title}{The sample average approximation method for stochastic discrete optimization}.
\newblock \bibinfo{journal}{SIAM Journal on Optimization} \bibinfo{volume}{12}, \bibinfo{pages}{479--502}.
\newblock \DOIprefix\doi{10.1137/S1052623499363220}.
%Type = Article
\bibitem[{Kumar et~al.(2026)Kumar, Ghimire and Chen}]{kumar2026robustness}
\bibinfo{author}{Kumar, A.}, \bibinfo{author}{Ghimire, A.}, \bibinfo{author}{Chen, J.}, \bibinfo{year}{2026}.
\newblock \bibinfo{title}{Robustness of the complementary frequency-shifting strategy in extended solid-state microwave reheating processes}.
\newblock \bibinfo{journal}{Food and Bioproducts Processing} \bibinfo{volume}{159}, \bibinfo{pages}{1--15}.
\newblock \URLprefix \url{https://doi.org/10.1016/j.fbp.2026.05.019}, \DOIprefix\doi{10.1016/j.fbp.2026.05.019}.
%Type = Article
\bibitem[{Kumar and Karim(2019)}]{R27}
\bibinfo{author}{Kumar, C.}, \bibinfo{author}{Karim, M.A.}, \bibinfo{year}{2019}.
\newblock \bibinfo{title}{{Microwave-convective drying of food materials: A critical review}}.
\newblock \bibinfo{journal}{Critical Reviews in Food Science and Nutrition} \bibinfo{volume}{59}, \bibinfo{pages}{379--394}.
\newblock \DOIprefix\doi{10.1080/10408398.2017.1373269}.
%Type = Article
\bibitem[{Lazarov and Sigmund(2011)}]{R66}
\bibinfo{author}{Lazarov, B.S.}, \bibinfo{author}{Sigmund, O.}, \bibinfo{year}{2011}.
\newblock \bibinfo{title}{{Filters in topology optimization based on Helmholtz-type differential equations}}.
\newblock \bibinfo{journal}{International Journal for Numerical Methods in Engineering} \bibinfo{volume}{86}, \bibinfo{pages}{765--781}.
\newblock \DOIprefix\doi{10.1002/nme.3072}.
%Type = Article
\bibitem[{Liu et~al.(2023)Liu, Shen, Liu, Gong, Liu, Zheng, Zhang and Yang}]{R29}
\bibinfo{author}{Liu, C.}, \bibinfo{author}{Shen, L.}, \bibinfo{author}{Liu, H.}, \bibinfo{author}{Gong, X.}, \bibinfo{author}{Liu, C.}, \bibinfo{author}{Zheng, X.}, \bibinfo{author}{Zhang, S.}, \bibinfo{author}{Yang, C.}, \bibinfo{year}{2023}.
\newblock \bibinfo{title}{{Improvement of Temperature Distribution Uniformity of Ready-to-Eat Rice during Microwave Reheating via Optimizing Packaging Structure}}.
\newblock \bibinfo{journal}{Foods} \bibinfo{volume}{12}, \bibinfo{pages}{2938}.
\newblock \DOIprefix\doi{10.3390/foods12152938}.
%Type = Article
\bibitem[{Liu et~al.(2024)Liu, Tian, Liu, Shen, Zhu, Liu, Zheng, Deng and Zhao}]{R30}
\bibinfo{author}{Liu, C.}, \bibinfo{author}{Tian, B.}, \bibinfo{author}{Liu, H.}, \bibinfo{author}{Shen, L.}, \bibinfo{author}{Zhu, Y.}, \bibinfo{author}{Liu, C.}, \bibinfo{author}{Zheng, X.}, \bibinfo{author}{Deng, X.}, \bibinfo{author}{Zhao, Y.}, \bibinfo{year}{2024}.
\newblock \bibinfo{title}{{Evaluation of Microwave Heating Uniformity for Ready-to-Eat Rice in Metalized Packaging Structure}}.
\newblock \bibinfo{journal}{Foods} \bibinfo{volume}{13}, \bibinfo{pages}{3979}.
\newblock \DOIprefix\doi{10.3390/foods13233979}.
%Type = Article
\bibitem[{Liu et~al.(2014)Liu, Ogiwara, Fukuoka and Sakai}]{liu}
\bibinfo{author}{Liu, S.}, \bibinfo{author}{Ogiwara, Y.}, \bibinfo{author}{Fukuoka, M.}, \bibinfo{author}{Sakai, N.}, \bibinfo{year}{2014}.
\newblock \bibinfo{title}{{Investigation and modeling of temperature changes in food heated in a flatbed microwave oven}}.
\newblock \bibinfo{journal}{Journal of Food Engineering} \bibinfo{volume}{131}, \bibinfo{pages}{142--153}.
\newblock \DOIprefix\doi{10.1016/j.jfoodeng.2014.01.028}.
%Type = Article
\bibitem[{Luan et~al.(2017)Luan, Wang, Tang and Jain}]{new1}
\bibinfo{author}{Luan, D.}, \bibinfo{author}{Wang, Y.}, \bibinfo{author}{Tang, J.}, \bibinfo{author}{Jain, D.}, \bibinfo{year}{2017}.
\newblock \bibinfo{title}{{Frequency Distribution in Domestic Microwave Ovens and Its Influence on Heating Pattern}}.
\newblock \bibinfo{journal}{Journal of Food Science} \bibinfo{volume}{82}, \bibinfo{pages}{429--436}.
\newblock \DOIprefix\doi{10.1111/1750-3841.13587}.
%Type = Article
\bibitem[{Miran and Palazoglu(2019)}]{R67}
\bibinfo{author}{Miran, W.}, \bibinfo{author}{Palazoglu, T.K.}, \bibinfo{year}{2019}.
\newblock \bibinfo{title}{{Development and experimental validation of a multiphysics model for 915 MHz microwave tempering of frozen food rotating on a turntable}}.
\newblock \bibinfo{journal}{Biosystems Engineering} \bibinfo{volume}{180}, \bibinfo{pages}{191--203}.
\newblock \DOIprefix\doi{10.1016/j.biosystemseng.2019.02.008}.
%Type = Article
\bibitem[{Mullin and Bows(1993)}]{mullin93}
\bibinfo{author}{Mullin, J.}, \bibinfo{author}{Bows, J.}, \bibinfo{year}{1993}.
\newblock \bibinfo{title}{Temperature measurement during microwave cooking}.
\newblock \bibinfo{journal}{Food Additives and Contaminants} \bibinfo{volume}{10}, \bibinfo{pages}{663--672}.
\newblock \DOIprefix\doi{10.1080/02652039309374193}.
%Type = Article
\bibitem[{Pham et~al.(2020)Pham, Khan and Karim}]{R68}
\bibinfo{author}{Pham, N.D.}, \bibinfo{author}{Khan, M.}, \bibinfo{author}{Karim, M.}, \bibinfo{year}{2020}.
\newblock \bibinfo{title}{{A mathematical model for predicting the transport process and quality changes during intermittent microwave convective drying}}.
\newblock \bibinfo{journal}{Food Chemistry} \bibinfo{volume}{325}, \bibinfo{pages}{126932}.
\newblock \DOIprefix\doi{10.1016/j.foodchem.2020.126932}.
%Type = Article
\bibitem[{Pitchai et~al.(2012a)Pitchai, Birla, Subbiah, Jones and Thippareddi}]{R36}
\bibinfo{author}{Pitchai, K.}, \bibinfo{author}{Birla, S.}, \bibinfo{author}{Subbiah, J.}, \bibinfo{author}{Jones, D.}, \bibinfo{author}{Thippareddi, H.}, \bibinfo{year}{2012}a.
\newblock \bibinfo{title}{{Coupled electromagnetic and heat transfer model for microwave heating in domestic ovens}}.
\newblock \bibinfo{journal}{Journal of Food Engineering} \bibinfo{volume}{112}, \bibinfo{pages}{100--111}.
\newblock \DOIprefix\doi{10.1016/j.jfoodeng.2012.03.013}.
%Type = Article
\bibitem[{Pitchai et~al.(2012b)Pitchai, Birla, Jones and Subbiah}]{pitch}
\bibinfo{author}{Pitchai, K.}, \bibinfo{author}{Birla, S.L.}, \bibinfo{author}{Jones, D.}, \bibinfo{author}{Subbiah, J.}, \bibinfo{year}{2012}b.
\newblock \bibinfo{title}{{Assessment of Heating Rate and Non-uniform Heating in Domestic Microwave Ovens}}.
\newblock \bibinfo{journal}{Journal of Microwave Power and Electromagnetic Energy} \bibinfo{volume}{46}, \bibinfo{pages}{229--240}.
\newblock \DOIprefix\doi{10.1080/08327823.2012.11689839}.
%Type = Article
\bibitem[{Pitchai et~al.(2014)Pitchai, Chen, Birla, Gonzalez, Jones and Subbiah}]{R37}
\bibinfo{author}{Pitchai, K.}, \bibinfo{author}{Chen, J.}, \bibinfo{author}{Birla, S.}, \bibinfo{author}{Gonzalez, R.}, \bibinfo{author}{Jones, D.}, \bibinfo{author}{Subbiah, J.}, \bibinfo{year}{2014}.
\newblock \bibinfo{title}{{A microwave heat transfer model for a rotating multi-component meal in a domestic oven: Development and validation}}.
\newblock \bibinfo{journal}{Journal of Food Engineering} \bibinfo{volume}{128}, \bibinfo{pages}{60--71}.
\newblock \DOIprefix\doi{10.1016/j.jfoodeng.2013.12.015}.
%Type = Article
\bibitem[{Pu et~al.(2017)Pu, Song, Song and Wang}]{R38}
\bibinfo{author}{Pu, G.}, \bibinfo{author}{Song, G.}, \bibinfo{author}{Song, C.}, \bibinfo{author}{Wang, J.}, \bibinfo{year}{2017}.
\newblock \bibinfo{title}{{Analysis of thermal effect using Coupled Hot-air and Microwave heating at different position of potato}}.
\newblock \bibinfo{journal}{Innovative Food Science \& Emerging Technologies} \bibinfo{volume}{41}, \bibinfo{pages}{244--250}.
\newblock \DOIprefix\doi{10.1016/j.ifset.2017.03.014}.
%Type = Article
\bibitem[{Punathil(2023)}]{R39}
\bibinfo{author}{Punathil, L.}, \bibinfo{year}{2023}.
\newblock \bibinfo{title}{{Effects of susceptor thickness on microwave heating of raw meat}}.
\newblock \bibinfo{journal}{Food and Bioproducts Processing} \bibinfo{volume}{141}, \bibinfo{pages}{116--127}.
\newblock \DOIprefix\doi{10.1016/j.fbp.2023.08.001}.
%Type = Article
\bibitem[{Pérez-Reyes et~al.(2021)Pérez-Reyes, Gómez-Salazar, López-Malo and Sosa-Morales}]{new2}
\bibinfo{author}{Pérez-Reyes, M.E.}, \bibinfo{author}{Gómez-Salazar, J.A.}, \bibinfo{author}{López-Malo, A.}, \bibinfo{author}{Sosa-Morales, M.E.}, \bibinfo{year}{2021}.
\newblock \bibinfo{title}{{Influence of fat content and water activity on the heating pattern of model systems submitted to microwave heating}}.
\newblock \bibinfo{journal}{Journal of Food Science} \bibinfo{volume}{86}, \bibinfo{pages}{5329--5339}.
\newblock \DOIprefix\doi{10.1111/1750-3841.15949}.
%Type = Article
\bibitem[{Rakesh and Datta(2011)}]{R40}
\bibinfo{author}{Rakesh, V.}, \bibinfo{author}{Datta, A.K.}, \bibinfo{year}{2011}.
\newblock \bibinfo{title}{{Microwave puffing: Determination of optimal conditions using a coupled multiphase porous media -- Large deformation model}}.
\newblock \bibinfo{journal}{Journal of Food Engineering} \bibinfo{volume}{107}, \bibinfo{pages}{152--163}.
\newblock \DOIprefix\doi{10.1016/j.jfoodeng.2011.06.031}.
%Type = Article
\bibitem[{Resurreccion et~al.(2015)Resurreccion, Luan, Tang, Liu, Tang, Pedrow and Cavalieri}]{R41}
\bibinfo{author}{Resurreccion, F.}, \bibinfo{author}{Luan, D.}, \bibinfo{author}{Tang, J.}, \bibinfo{author}{Liu, F.}, \bibinfo{author}{Tang, Z.}, \bibinfo{author}{Pedrow, P.}, \bibinfo{author}{Cavalieri, R.}, \bibinfo{year}{2015}.
\newblock \bibinfo{title}{{Effect of changes in microwave frequency on heating patterns of foods in a microwave assisted thermal sterilization system}}.
\newblock \bibinfo{journal}{Journal of Food Engineering} \bibinfo{volume}{150}, \bibinfo{pages}{99--105}.
\newblock \DOIprefix\doi{10.1016/j.jfoodeng.2014.10.002}.
%Type = Article
\bibitem[{Roohi and Hashemi(2020)}]{R69}
\bibinfo{author}{Roohi, R.}, \bibinfo{author}{Hashemi, S.M.B.}, \bibinfo{year}{2020}.
\newblock \bibinfo{title}{{Experimental, heat transfer and microbial inactivation modeling of microwave pasteurization of carrot slices as an efficient and clean process}}.
\newblock \bibinfo{journal}{Food and Bioproducts Processing} \bibinfo{volume}{121}, \bibinfo{pages}{113--122}.
\newblock \DOIprefix\doi{10.1016/j.fbp.2020.01.015}.
%Type = Article
\bibitem[{Saltelli and Annoni(2010)}]{sa10}
\bibinfo{author}{Saltelli, A.}, \bibinfo{author}{Annoni, P.}, \bibinfo{year}{2010}.
\newblock \bibinfo{title}{How to avoid a perfunctory sensitivity analysis}.
\newblock \bibinfo{journal}{Environmental Modelling and Software} \bibinfo{volume}{25}, \bibinfo{pages}{1508--1517}.
\newblock \DOIprefix\doi{10.1016/j.envsoft.2010.04.012}.
%Type = Article
\bibitem[{Samanta and Basak(2008)}]{R43}
\bibinfo{author}{Samanta, S.K.}, \bibinfo{author}{Basak, T.}, \bibinfo{year}{2008}.
\newblock \bibinfo{title}{{Theoretical analysis of efficient microwave processing of oil--water emulsions attached with various ceramic plates}}.
\newblock \bibinfo{journal}{Food Research International} \bibinfo{volume}{41}, \bibinfo{pages}{386--403}.
\newblock \DOIprefix\doi{10.1016/j.foodres.2008.01.003}.
%Type = Article
\bibitem[{Sawyer(1985)}]{new12}
\bibinfo{author}{Sawyer, C.A.}, \bibinfo{year}{1985}.
\newblock \bibinfo{title}{{Post-Processing Temperature Rise in Foods: Conventional Hot Air and Microwave Ovens}}.
\newblock \bibinfo{journal}{Journal of Food Protection} \bibinfo{volume}{48}, \bibinfo{pages}{429--434}.
\newblock \DOIprefix\doi{10.4315/0362-028X-48.5.429}.
%Type = Article
\bibitem[{Schiffmann(2013)}]{new10}
\bibinfo{author}{Schiffmann, R.F.}, \bibinfo{year}{2013}.
\newblock \bibinfo{title}{{Microwave ovens and food safety: preparation of Not-Ready-to-Eat products in standard and smart ovens}}.
\newblock \bibinfo{journal}{Journal of Microwave Power and Electromagnetic Energy} \bibinfo{volume}{47}, \bibinfo{pages}{46--62}.
\newblock \DOIprefix\doi{10.1080/08327823.2013.11689845}.
%Type = Article
\bibitem[{Siguemoto et~al.(2021)Siguemoto, Gut, Dimitrakis, Curet and Boillereaux}]{R70}
\bibinfo{author}{Siguemoto, E.S.}, \bibinfo{author}{Gut, J.A.W.}, \bibinfo{author}{Dimitrakis, G.}, \bibinfo{author}{Curet, S.}, \bibinfo{author}{Boillereaux, L.}, \bibinfo{year}{2021}.
\newblock \bibinfo{title}{{Evaluation of Microwave Applicator Design on Electromagnetic Field Distribution and Heating Pattern of Cooked Peeled Shrimp}}.
\newblock \bibinfo{journal}{Foods} \bibinfo{volume}{10}, \bibinfo{pages}{1903}.
\newblock \DOIprefix\doi{10.3390/foods10081903}.
%Type = Article
\bibitem[{Singh et~al.(2022)Singh, Singh, Patel, Sinha, Arya and Singh}]{R46}
\bibinfo{author}{Singh, D.}, \bibinfo{author}{Singh, S.}, \bibinfo{author}{Patel, S.K.}, \bibinfo{author}{Sinha, S.}, \bibinfo{author}{Arya, R.K.}, \bibinfo{author}{Singh, D.}, \bibinfo{year}{2022}.
\newblock \bibinfo{title}{{Experimental investigation of different-shaped microwave-heated potatoes: thermal and quality characteristics analysis for food preservation}}.
\newblock \bibinfo{journal}{Environmental Science and Pollution Research} \bibinfo{volume}{30}, \bibinfo{pages}{8416--8428}.
\newblock \DOIprefix\doi{10.1007/s11356-021-18473-4}.
%Type = Article
\bibitem[{Song et~al.(2018)Song, Chen, Pu, Li, Chen, Meng and Wang}]{R71}
\bibinfo{author}{Song, C.}, \bibinfo{author}{Chen, Y.}, \bibinfo{author}{Pu, H.}, \bibinfo{author}{Li, Z.}, \bibinfo{author}{Chen, H.}, \bibinfo{author}{Meng, L.}, \bibinfo{author}{Wang, Y.}, \bibinfo{year}{2018}.
\newblock \bibinfo{title}{{Modeling Microwave Heating of Frozen Chinese Fast Foods Based on Dielectric Properties}}.
\newblock \bibinfo{journal}{International Journal of Food Engineering} \bibinfo{volume}{14}, \bibinfo{pages}{20180169}.
\newblock \DOIprefix\doi{10.1515/ijfe-2018-0169}.
%Type = Inproceedings
\bibitem[{Song et~al.(2024)Song, Pan, Ge, Qiu, Kumar and Chen}]{song}
\bibinfo{author}{Song, Y.}, \bibinfo{author}{Pan, H.}, \bibinfo{author}{Ge, L.}, \bibinfo{author}{Qiu, L.}, \bibinfo{author}{Kumar, S.}, \bibinfo{author}{Chen, Y.C.}, \bibinfo{year}{2024}.
\newblock \bibinfo{title}{{MicroSurf: Guiding Energy Distribution inside Microwave Oven with Metasurfaces}}, in: \bibinfo{booktitle}{Proceedings of the 30th Annual International Conference on Mobile Computing and Networking}, \bibinfo{publisher}{ACM}. pp. \bibinfo{pages}{1346--1360}.
\newblock \DOIprefix\doi{10.1145/3636534.3690697}.
%Type = Article
\bibitem[{Soni et~al.(2020)Soni, Smith, Thompson and Brightwell}]{R73}
\bibinfo{author}{Soni, A.}, \bibinfo{author}{Smith, J.}, \bibinfo{author}{Thompson, A.}, \bibinfo{author}{Brightwell, G.}, \bibinfo{year}{2020}.
\newblock \bibinfo{title}{{Microwave-induced thermal sterilization- A review on history, technical progress, advantages and challenges as compared to the conventional methods}}.
\newblock \bibinfo{journal}{Trends in Food Science \& Technology} \bibinfo{volume}{97}, \bibinfo{pages}{433--442}.
\newblock \DOIprefix\doi{10.1016/j.tifs.2020.01.030}.
%Type = Article
\bibitem[{Soto-Reyes et~al.(2015)Soto-Reyes, Temis-Pérez, López-Malo, Rojas-Laguna and Sosa-Morales}]{new6}
\bibinfo{author}{Soto-Reyes, N.}, \bibinfo{author}{Temis-Pérez, A.L.}, \bibinfo{author}{López-Malo, A.}, \bibinfo{author}{Rojas-Laguna, R.}, \bibinfo{author}{Sosa-Morales, M.E.}, \bibinfo{year}{2015}.
\newblock \bibinfo{title}{{Effects of shape and size of agar gels on heating uniformity during pulsed microwave treatment}}.
\newblock \bibinfo{journal}{Journal of Food Science} \bibinfo{volume}{80}, \bibinfo{pages}{E1021--E1025}.
\newblock \DOIprefix\doi{10.1111/1750-3841.12854}.
%Type = Article
\bibitem[{{Student}(1908)}]{student08}
\bibinfo{author}{{Student}}, \bibinfo{year}{1908}.
\newblock \bibinfo{title}{The probable error of a mean}.
\newblock \bibinfo{journal}{Biometrika} \bibinfo{volume}{6}, \bibinfo{pages}{1--25}.
\newblock \DOIprefix\doi{10.1093/biomet/6.1.1}.
%Type = Article
\bibitem[{Su et~al.(2026)Su, Gao, Ma and Zhang}]{R47}
\bibinfo{author}{Su, T.}, \bibinfo{author}{Gao, X.}, \bibinfo{author}{Ma, Y.}, \bibinfo{author}{Zhang, Z.}, \bibinfo{year}{2026}.
\newblock \bibinfo{title}{{Impact of differently-shaped adjacent object on microwave heating uniformity and energy efficiency of multiple specimens}}.
\newblock \bibinfo{journal}{Food and Bioproducts Processing} \bibinfo{volume}{156}, \bibinfo{pages}{47--70}.
\newblock \DOIprefix\doi{10.1016/j.fbp.2025.12.021}.
%Type = Article
\bibitem[{Su et~al.(2022)Su, Zhang, Zhang, Wang and Zhang}]{R74}
\bibinfo{author}{Su, T.}, \bibinfo{author}{Zhang, W.}, \bibinfo{author}{Zhang, Z.}, \bibinfo{author}{Wang, X.}, \bibinfo{author}{Zhang, S.}, \bibinfo{year}{2022}.
\newblock \bibinfo{title}{{Energy utilization and heating uniformity of multiple specimens heated in a domestic microwave oven}}.
\newblock \bibinfo{journal}{Food and Bioproducts Processing} \bibinfo{volume}{132}, \bibinfo{pages}{35--51}.
\newblock \DOIprefix\doi{10.1016/j.fbp.2021.12.008}.
%Type = Article
\bibitem[{{Taghian Dinani} et~al.(2021){Taghian Dinani}, Jenn and Kulozik}]{new7}
\bibinfo{author}{{Taghian Dinani}, S.}, \bibinfo{author}{Jenn, A.}, \bibinfo{author}{Kulozik, U.}, \bibinfo{year}{2021}.
\newblock \bibinfo{title}{{Effect of Vertical and Horizontal Sample Orientations on Uniformity of Microwave Heating Produced by Magnetron and Solid-State Generators}}.
\newblock \bibinfo{journal}{Foods} \bibinfo{volume}{10}, \bibinfo{pages}{1986}.
\newblock \DOIprefix\doi{10.3390/foods10091986}.
%Type = Article
\bibitem[{Tang(2015)}]{safety}
\bibinfo{author}{Tang, J.}, \bibinfo{year}{2015}.
\newblock \bibinfo{title}{{Unlocking Potentials of Microwaves for Food Safety and Quality}}.
\newblock \bibinfo{journal}{Journal of Food Science} \bibinfo{volume}{80}.
\newblock \DOIprefix\doi{10.1111/1750-3841.12959}.
%Type = Article
\bibitem[{Tepnatim et~al.(2021)Tepnatim, Daud and Kamonpatana}]{R48}
\bibinfo{author}{Tepnatim, W.}, \bibinfo{author}{Daud, W.}, \bibinfo{author}{Kamonpatana, P.}, \bibinfo{year}{2021}.
\newblock \bibinfo{title}{{Simulation of Thermal and Electric Field Distribution in Packaged Sausages Heated in a Stationary Versus a Rotating Microwave Oven}}.
\newblock \bibinfo{journal}{Foods} \bibinfo{volume}{10}, \bibinfo{pages}{1622}.
\newblock \DOIprefix\doi{10.3390/foods10071622}.
%Type = Article
\bibitem[{Tian et~al.(2025)Tian, Feng, Gao, Chen, Chen, Shi and Lao}]{R49}
\bibinfo{author}{Tian, W.}, \bibinfo{author}{Feng, X.}, \bibinfo{author}{Gao, L.}, \bibinfo{author}{Chen, K.}, \bibinfo{author}{Chen, Y.}, \bibinfo{author}{Shi, J.}, \bibinfo{author}{Lao, H.}, \bibinfo{year}{2025}.
\newblock \bibinfo{title}{{Improvement of Microwave Heating Uniformity Using Symmetrical Stirring}}.
\newblock \bibinfo{journal}{Symmetry} \bibinfo{volume}{17}, \bibinfo{pages}{659}.
\newblock \DOIprefix\doi{10.3390/sym17050659}.
%Type = Article
\bibitem[{Topcam and Erdogdu(2021)}]{R76}
\bibinfo{author}{Topcam, H.}, \bibinfo{author}{Erdogdu, F.}, \bibinfo{year}{2021}.
\newblock \bibinfo{title}{{Designing system cavity geometry and optimizing process variables for continuous flow microwave processing}}.
\newblock \bibinfo{journal}{Food and Bioproducts Processing} \bibinfo{volume}{127}, \bibinfo{pages}{295--308}.
\newblock \DOIprefix\doi{10.1016/j.fbp.2021.03.006}.
%Type = Article
\bibitem[{Verma et~al.(2024)Verma, Yang, Gan, Fathy, Morgan and Chen}]{verma}
\bibinfo{author}{Verma, K.}, \bibinfo{author}{Yang, R.}, \bibinfo{author}{Gan, H.}, \bibinfo{author}{Fathy, A.}, \bibinfo{author}{Morgan, M.}, \bibinfo{author}{Chen, J.}, \bibinfo{year}{2024}.
\newblock \bibinfo{title}{{An integrated numerical and analytical model to understand the effect of relative phase in a dual-port solid-state microwave heating process}}.
\newblock \bibinfo{journal}{Journal of Food Engineering} \bibinfo{volume}{367}, \bibinfo{pages}{111869}.
\newblock \DOIprefix\doi{10.1016/j.jfoodeng.2023.111869}.
%Type = Article
\bibitem[{Virtanen et~al.(2020)Virtanen, Gommers, Oliphant, Haberland, Reddy, Cournapeau, Burovski, Peterson, Weckesser, Bright, van~der Walt, Brett et~al.}]{scipy}
\bibinfo{author}{Virtanen, P.}, \bibinfo{author}{Gommers, R.}, \bibinfo{author}{Oliphant, T.E.}, \bibinfo{author}{Haberland, M.}, \bibinfo{author}{Reddy, T.}, \bibinfo{author}{Cournapeau, D.}, \bibinfo{author}{Burovski, E.}, \bibinfo{author}{Peterson, P.}, \bibinfo{author}{Weckesser, W.}, \bibinfo{author}{Bright, J.}, \bibinfo{author}{van~der Walt, S.J.}, \bibinfo{author}{Brett, M.}, et~al., \bibinfo{year}{2020}.
\newblock \bibinfo{title}{{SciPy 1.0: fundamental algorithms for scientific computing in Python}}.
\newblock \bibinfo{journal}{Nature Methods} \bibinfo{volume}{17}, \bibinfo{pages}{261--272}.
\newblock \DOIprefix\doi{10.1038/s41592-019-0686-2}.
%Type = Article
\bibitem[{WATABE and OKINO(1993)}]{ga}
\bibinfo{author}{WATABE, H.}, \bibinfo{author}{OKINO, N.}, \bibinfo{year}{1993}.
\newblock \bibinfo{title}{{An Evolutional Shape Design by Genetic Algorithm.}}
\newblock \bibinfo{journal}{Journal of the Japan Society for Precision Engineering} \bibinfo{volume}{59}, \bibinfo{pages}{1471--1476}.
\newblock \DOIprefix\doi{10.2493/jjspe.59.1471}.
%Type = Article
\bibitem[{Wu et~al.(2026)Wu, Zhang, Huang, Zhang, Zou and Shi}]{new11}
\bibinfo{author}{Wu, Y.}, \bibinfo{author}{Zhang, J.}, \bibinfo{author}{Huang, X.}, \bibinfo{author}{Zhang, X.}, \bibinfo{author}{Zou, X.}, \bibinfo{author}{Shi, J.}, \bibinfo{year}{2026}.
\newblock \bibinfo{title}{{Microwave heating uniformity enhancement based on multi-walled carbon nanotube/chitosan packaging}}.
\newblock \bibinfo{journal}{Food Chemistry} \bibinfo{volume}{508}, \bibinfo{pages}{148350}.
\newblock \DOIprefix\doi{10.1016/j.foodchem.2026.148350}.
%Type = Article
\bibitem[{Yan et~al.(2023)Yan, Meng, Yang, Du, Jiao, Zhang, Huang, Zhao, Zhang, Chen and Fan}]{R78}
\bibinfo{author}{Yan, B.}, \bibinfo{author}{Meng, L.}, \bibinfo{author}{Yang, H.}, \bibinfo{author}{Du, L.}, \bibinfo{author}{Jiao, X.}, \bibinfo{author}{Zhang, N.}, \bibinfo{author}{Huang, J.}, \bibinfo{author}{Zhao, J.}, \bibinfo{author}{Zhang, H.}, \bibinfo{author}{Chen, W.}, \bibinfo{author}{Fan, D.}, \bibinfo{year}{2023}.
\newblock \bibinfo{title}{{Microwave heating process of moderate-minced surimi based on multiphase porous media model}}.
\newblock \bibinfo{journal}{Journal of Food Science} \bibinfo{volume}{88}, \bibinfo{pages}{273--292}.
\newblock \DOIprefix\doi{10.1111/1750-3841.16408}.
%Type = Article
\bibitem[{Yan et~al.(2025)Yan, Wang and Yin}]{R52}
\bibinfo{author}{Yan, L.}, \bibinfo{author}{Wang, C.}, \bibinfo{author}{Yin, X.}, \bibinfo{year}{2025}.
\newblock \bibinfo{title}{{A Review of Methods for Improving Microwave Heating Uniformity}}.
\newblock \bibinfo{journal}{Microwave} \bibinfo{volume}{1}, \bibinfo{pages}{12}.
\newblock \DOIprefix\doi{10.3390/microwave1030012}.
%Type = Article
\bibitem[{Yan et~al.(2026)Yan, Zhou, Qin, Chen and Li}]{pine}
\bibinfo{author}{Yan, W.M.}, \bibinfo{author}{Zhou, Y.S.}, \bibinfo{author}{Qin, M.}, \bibinfo{author}{Chen, B.L.}, \bibinfo{author}{Li, C.H.}, \bibinfo{year}{2026}.
\newblock \bibinfo{title}{{Coupled heat transfer and temperature uniformity analysis in vacuum microwave drying of pineapple}}.
\newblock \bibinfo{journal}{Applied Thermal Engineering} \bibinfo{volume}{282}, \bibinfo{pages}{128837}.
\newblock \DOIprefix\doi{10.1016/j.applthermaleng.2025.128837}.
%Type = Article
\bibitem[{Yang et~al.(2026)Yang, Wu, Yang, Chen, Yan, Li, Chen and Fan}]{ceramic}
\bibinfo{author}{Yang, F.}, \bibinfo{author}{Wu, Y.}, \bibinfo{author}{Yang, H.}, \bibinfo{author}{Chen, L.}, \bibinfo{author}{Yan, B.}, \bibinfo{author}{Li, X.}, \bibinfo{author}{Chen, X.}, \bibinfo{author}{Fan, D.}, \bibinfo{year}{2026}.
\newblock \bibinfo{title}{{Decoupling microwave heating efficiency from food property variations: A reduced-gradient index metamaterial strategy for superior efficiency and uniformity}}.
\newblock \bibinfo{journal}{Current Research in Food Science} \bibinfo{volume}{12}, \bibinfo{pages}{101304}.
\newblock \DOIprefix\doi{10.1016/j.crfs.2026.101304}.
%Type = Article
\bibitem[{Yang and Chen(2021)}]{R79}
\bibinfo{author}{Yang, R.}, \bibinfo{author}{Chen, J.}, \bibinfo{year}{2021}.
\newblock \bibinfo{title}{{Mechanistic and Machine Learning Modeling of Microwave Heating Process in Domestic Ovens: A Review}}.
\newblock \bibinfo{journal}{Foods} \bibinfo{volume}{10}, \bibinfo{pages}{2029}.
\newblock \DOIprefix\doi{10.3390/foods10092029}.
%Type = Article
\bibitem[{Yang and Chen(2024)}]{new4}
\bibinfo{author}{Yang, R.}, \bibinfo{author}{Chen, J.}, \bibinfo{year}{2024}.
\newblock \bibinfo{title}{{Heating performance of dual-source microwave heating using different frequency shifting strategies in a solid-state system}}.
\newblock \bibinfo{journal}{Food Research International} \bibinfo{volume}{175}, \bibinfo{pages}{113781}.
\newblock \DOIprefix\doi{10.1016/j.foodres.2023.113781}.
%Type = Article
\bibitem[{Yang et~al.(2022a)Yang, Fathy, Morgan and Chen}]{R53}
\bibinfo{author}{Yang, R.}, \bibinfo{author}{Fathy, A.E.}, \bibinfo{author}{Morgan, M.T.}, \bibinfo{author}{Chen, J.}, \bibinfo{year}{2022}a.
\newblock \bibinfo{title}{{Development of a complementary-frequency strategy to improve microwave heating of gellan gel in a solid-state system}}.
\newblock \bibinfo{journal}{Journal of Food Engineering} \bibinfo{volume}{314}, \bibinfo{pages}{110763}.
\newblock \DOIprefix\doi{10.1016/j.jfoodeng.2021.110763}.
%Type = Article
\bibitem[{Yang et~al.(2022b)Yang, Fathy, Morgan and Chen}]{new0}
\bibinfo{author}{Yang, R.}, \bibinfo{author}{Fathy, A.E.}, \bibinfo{author}{Morgan, M.T.}, \bibinfo{author}{Chen, J.}, \bibinfo{year}{2022}b.
\newblock \bibinfo{title}{{Development of online closed-loop frequency shifting strategies to improve heating performance of foods in a solid-state microwave system}}.
\newblock \bibinfo{journal}{Food Research International} \bibinfo{volume}{154}, \bibinfo{pages}{110985}.
\newblock \DOIprefix\doi{10.1016/j.foodres.2022.110985}.
%Type = Article
\bibitem[{Yang et~al.(2024)Yang, Wang and Chen}]{ml}
\bibinfo{author}{Yang, R.}, \bibinfo{author}{Wang, Z.}, \bibinfo{author}{Chen, J.}, \bibinfo{year}{2024}.
\newblock \bibinfo{title}{{3-D geometric design of microwaveable food products for optimal heating uniformity based on machine learning-supervised multiphysics models}}.
\newblock \bibinfo{journal}{Food and Bioproducts Processing} \bibinfo{volume}{147}, \bibinfo{pages}{393--405}.
\newblock \DOIprefix\doi{10.1016/j.fbp.2024.07.017}.
%Type = Article
\bibitem[{Ye et~al.(2017)Ye, Hong, Wu, Wu, Liao, Zhu, Yang and Huang}]{stir}
\bibinfo{author}{Ye, J.}, \bibinfo{author}{Hong, T.}, \bibinfo{author}{Wu, Y.}, \bibinfo{author}{Wu, L.}, \bibinfo{author}{Liao, Y.}, \bibinfo{author}{Zhu, H.}, \bibinfo{author}{Yang, Y.}, \bibinfo{author}{Huang, K.}, \bibinfo{year}{2017}.
\newblock \bibinfo{title}{{Model Stirrer Based on a Multi-Material Turntable for Microwave Processing Materials}}.
\newblock \bibinfo{journal}{Materials} \bibinfo{volume}{10}, \bibinfo{pages}{95}.
\newblock \DOIprefix\doi{10.3390/ma10020095}.
%Type = Article
\bibitem[{Ye et~al.(2021a)Ye, Xia, Yi, Zhu, Yang, Huang and Shi}]{R80}
\bibinfo{author}{Ye, J.}, \bibinfo{author}{Xia, Y.}, \bibinfo{author}{Yi, Q.}, \bibinfo{author}{Zhu, H.}, \bibinfo{author}{Yang, Y.}, \bibinfo{author}{Huang, K.}, \bibinfo{author}{Shi, K.}, \bibinfo{year}{2021}a.
\newblock \bibinfo{title}{{Multiphysics modeling of microwave heating of solid samples in rotary lifting motion in a rectangular multi-mode cavity}}.
\newblock \bibinfo{journal}{Innovative Food Science \& Emerging Technologies} \bibinfo{volume}{73}, \bibinfo{pages}{102767}.
\newblock \DOIprefix\doi{10.1016/j.ifset.2021.102767}.
%Type = Article
\bibitem[{Ye et~al.(2021b)Ye, Xu, Zhang, Zhu, Huang, Li, Wang, Zhou and Wu}]{R81}
\bibinfo{author}{Ye, J.}, \bibinfo{author}{Xu, C.}, \bibinfo{author}{Zhang, C.}, \bibinfo{author}{Zhu, H.}, \bibinfo{author}{Huang, K.}, \bibinfo{author}{Li, Q.}, \bibinfo{author}{Wang, J.}, \bibinfo{author}{Zhou, L.}, \bibinfo{author}{Wu, Y.}, \bibinfo{year}{2021}b.
\newblock \bibinfo{title}{{A hybrid ALE/implicit function method for simulating microwave heating with rotating objects of arbitrary shape}}.
\newblock \bibinfo{journal}{Journal of Food Engineering} \bibinfo{volume}{302}, \bibinfo{pages}{110551}.
\newblock \DOIprefix\doi{10.1016/j.jfoodeng.2021.110551}.
%Type = Article
\bibitem[{Yu et~al.(2027a)Yu, Ma, Su, Xu and Fan}]{dims}
\bibinfo{author}{Yu, H.}, \bibinfo{author}{Ma, Y.}, \bibinfo{author}{Su, T.}, \bibinfo{author}{Xu, M.}, \bibinfo{author}{Fan, Y.}, \bibinfo{year}{2027}a.
\newblock \bibinfo{title}{{Effects of container geometry and dimensions on microwave heating uniformity in foods}}.
\newblock \bibinfo{journal}{Food and Bioproducts Processing} \bibinfo{volume}{161}, \bibinfo{pages}{55--75}.
\newblock \DOIprefix\doi{10.1016/j.fbp.2026.12.004}.
%Type = Article
\bibitem[{Yu et~al.(2026)Yu, Ma, Xia, Fan and Xu}]{R54}
\bibinfo{author}{Yu, H.}, \bibinfo{author}{Ma, Y.}, \bibinfo{author}{Xia, L.}, \bibinfo{author}{Fan, Y.}, \bibinfo{author}{Xu, M.}, \bibinfo{year}{2026}.
\newblock \bibinfo{title}{{Influence of container parameters on the uniformity of samples during microwave heating}}.
\newblock \bibinfo{journal}{Food and Bioproducts Processing} \bibinfo{volume}{157}, \bibinfo{pages}{645--661}.
\newblock \DOIprefix\doi{10.1016/j.fbp.2026.04.010}.
%Type = Article
\bibitem[{Yu et~al.(2027b)Yu, Ma, Xu, Fan and Su}]{yu}
\bibinfo{author}{Yu, H.}, \bibinfo{author}{Ma, Y.}, \bibinfo{author}{Xu, M.}, \bibinfo{author}{Fan, Y.}, \bibinfo{author}{Su, T.}, \bibinfo{year}{2027}b.
\newblock \bibinfo{title}{{Influence of container material and configuration on the microwave heating uniformity of samples}}.
\newblock \bibinfo{journal}{Journal of Food Engineering} \bibinfo{volume}{424}, \bibinfo{pages}{113298}.
\newblock \DOIprefix\doi{10.1016/j.jfoodeng.2026.113298}.
%Type = Inproceedings
\bibitem[{Zhang et~al.(2024)Zhang, Wang, Feng, Li, Liu and Li}]{diffuse}
\bibinfo{author}{Zhang, Y.}, \bibinfo{author}{Wang, R.}, \bibinfo{author}{Feng, Y.}, \bibinfo{author}{Li, Q.}, \bibinfo{author}{Liu, L.}, \bibinfo{author}{Li, Z.}, \bibinfo{year}{2024}.
\newblock \bibinfo{title}{{Improving Heating Uniformity of Microwave Oven Using Diffusing Metasurfaces}}, in: \bibinfo{booktitle}{2024 IEEE 12th Asia-Pacific Conference on Antennas and Propagation (APCAP)}, \bibinfo{publisher}{IEEE}. pp. \bibinfo{pages}{1--2}.
\newblock \DOIprefix\doi{10.1109/apcap62011.2024.10881487}.
%Type = Article
\bibitem[{Zhou et~al.(2022)Zhou, Wang and Yang}]{R85}
\bibinfo{author}{Zhou, J.}, \bibinfo{author}{Wang, Y.}, \bibinfo{author}{Yang, X.Q.}, \bibinfo{year}{2022}.
\newblock \bibinfo{title}{{Shape Optimization of Microwave Cavity Using Arbitrary Lagrangian--Euler Method to Improve the Heating Uniformity}}.
\newblock \bibinfo{journal}{IEEE Transactions on Microwave Theory and Techniques} \bibinfo{volume}{70}, \bibinfo{pages}{1932--1942}.
\newblock \DOIprefix\doi{10.1109/tmtt.2021.3129774}.
%Type = Article
\bibitem[{Zhou et~al.(2020)Zhou, Yang, Chu, Li and Yuan}]{R84}
\bibinfo{author}{Zhou, J.}, \bibinfo{author}{Yang, X.}, \bibinfo{author}{Chu, Y.}, \bibinfo{author}{Li, X.}, \bibinfo{author}{Yuan, J.}, \bibinfo{year}{2020}.
\newblock \bibinfo{title}{{A novel algorithm approach for rapid simulated microwave heating of food moving on a conveyor belt}}.
\newblock \bibinfo{journal}{Journal of Food Engineering} \bibinfo{volume}{282}, \bibinfo{pages}{110029}.
\newblock \DOIprefix\doi{10.1016/j.jfoodeng.2020.110029}.
%Type = Article
\bibitem[{Zhou et~al.(2023)Zhou, Tang, Pedrow, Sablani and Tang}]{zhou}
\bibinfo{author}{Zhou, X.}, \bibinfo{author}{Tang, Z.}, \bibinfo{author}{Pedrow, P.D.}, \bibinfo{author}{Sablani, S.S.}, \bibinfo{author}{Tang, J.}, \bibinfo{year}{2023}.
\newblock \bibinfo{title}{{Microwave heating based on solid-state generators: New insights into heating pattern, uniformity, and energy absorption in foods}}.
\newblock \bibinfo{journal}{Journal of Food Engineering} \bibinfo{volume}{357}, \bibinfo{pages}{111650}.
\newblock \DOIprefix\doi{10.1016/j.jfoodeng.2023.111650}.
%Type = Article
\bibitem[{Zhu et~al.(2015)Zhu, Gulati, Datta and Huang}]{R55}
\bibinfo{author}{Zhu, H.}, \bibinfo{author}{Gulati, T.}, \bibinfo{author}{Datta, A.K.}, \bibinfo{author}{Huang, K.}, \bibinfo{year}{2015}.
\newblock \bibinfo{title}{{Microwave drying of spheres: Coupled electromagnetics-multiphase transport modeling with experimentation. Part I: Model development and experimental methodology}}.
\newblock \bibinfo{journal}{Food and Bioproducts Processing} \bibinfo{volume}{96}, \bibinfo{pages}{314--325}.
\newblock \DOIprefix\doi{10.1016/j.fbp.2015.08.003}.
%Type = Article
\bibitem[{Zhu et~al.(2023)Zhu, Su, Yang, Wu, Ye, Huang and Yang}]{R56}
\bibinfo{author}{Zhu, H.}, \bibinfo{author}{Su, J.}, \bibinfo{author}{Yang, F.}, \bibinfo{author}{Wu, Y.}, \bibinfo{author}{Ye, J.}, \bibinfo{author}{Huang, K.}, \bibinfo{author}{Yang, Y.}, \bibinfo{year}{2023}.
\newblock \bibinfo{title}{{Effect of lossy thin-walled cylindrical food containers on microwave heating performance}}.
\newblock \bibinfo{journal}{Journal of Food Engineering} \bibinfo{volume}{337}, \bibinfo{pages}{111232}.
\newblock \DOIprefix\doi{10.1016/j.jfoodeng.2022.111232}.

\end{thebibliography}

\clearpage

\appendix
\renewcommand{\thefigure}{S\arabic{figure}}
\renewcommand{\thetable}{S\arabic{table}}
\section{Numerical implementation and checks}\label{app:num}

\subsection{Why impose radial symmetry?}
Orientation affects energy absorption in model foods \citep{new7}. For a circular load of radius $R=80\mm$, define $u=(x^2+y^2)/R^2$. A rotation preserves $u$ and therefore the surface height. For the primary comparison we aligned the turntable axis, plate centre and area centroid of the food footprint (Fig.~\ref{fig:oven}). A material point starting at polar coordinates $(r,\theta)$ samples the incident intensity $I(r,\theta+\Omega t)$ at angular speed $\Omega$. Its full-turn mean is
\[
 \bar I(r)=\frac{1}{2\pi}\int_0^{2\pi}I(r,\phi)\,d\phi .
\]
Different radii can still receive different doses (Fig.~\ref{fig:rotation}). A radial plate can change the local food depth along each circular path without requiring a preferred starting orientation.

The coordinate $u$ is also the fraction of the disk area enclosed by a circle of radius $r$. For example, half the radius encloses only a quarter of the area. Equal increments of $u$ therefore give annuli of equal area, allowing us to calculate area averages without giving the innermost rings too much weight. We used the same coordinate to distribute the spline knots. Each coefficient then affects a comparable area of the plate, even though adjacent knots lie closer together near the rim.
\fig{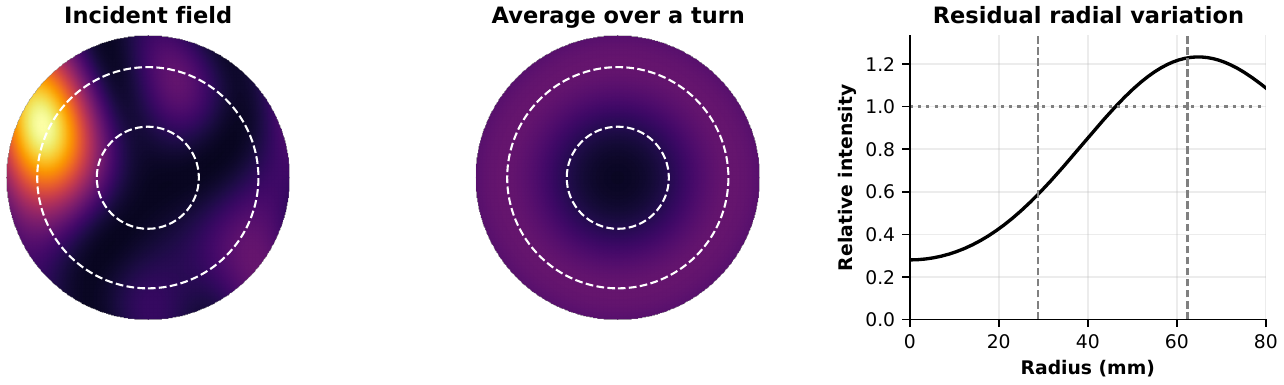}{1}{A stationary incident pattern, its full-turn average and the remaining radial variation. Dashed circles mark two trajectories. A relative intensity of one equals the disk average.}

Cubic B-splines give local control of smooth geometry \citep{splines,R66}. With $P=15$ coefficients, $P-3$ equal knot intervals and four copies of each endpoint, we used
\[
 S=\sum_{i=1}^P c_i N_i(2u-1),\quad |c_i|\le1.5\mm,\quad w=(1-u^3)^2 .
\]
For footprint average $\mathcal A$, plate height $p$ and nominal fill $h$,
\begin{equation}
 p=5\mm+w\left(S-\frac{\mathcal A(wS)}{\mathcal A(w)}\right),\quad d=h+5\mm-p .
 \label{eq:profile}
\end{equation}
Weighted centring conserves material volume. The taper joins a 5~mm annulus extending to a radius of 100~mm. The planar base supports the entire footprint under ideal contact. (Appendix B.1 provides the geometric constraints.)

For each candidate we subtracted a single weighted mean from the spline before applying the taper. Subtracting a constant after tapering would change the rim height. The chosen order gives both zero mean relief on the disk and zero slope at the join. With the food surface level, every cubic millimetre displaced by a rise in the plate must be accommodated in a recess elsewhere. Thus a thinner layer at one radius cannot improve the score simply by reducing the amount of food heated. Setting every coefficient to zero recovers the flat control exactly.

\subsection{Household oven dimensions and exposure design}
Cavity dimensions set the spacing of resonant modes \citep{zhou}. We used domestic appliance dimensions to keep our spatial scales plausible and varied the feed because even small frequency and load changes can alter the heating pattern \citep{new1}. The numerical ranges below define an ensemble for sensitivity testing. They are not estimates of household usage frequencies.

Table~\ref{tab:ovens} lists the appliances used to define the spatial scales. Model names link to manufacturer documentation. The tray diameter checks nominal clearance for the 200~mm plate. The three cavity dimensions enter the mode calculation. Rated microwave output is distinct from mains input. All computations assume 2.45~GHz.

\begin{table}[htbp]\setlength{\tabcolsep}{3pt}\centering\small
\caption{Household microwave specifications. Dimensions follow width, height and depth. Select a model name to open the manufacturer's manual or specification page.}\label{tab:ovens}\par\medskip
\setlength{\tabcolsep}{2pt}
\begin{tabular}{clccc}\toprule
\textbf{ID}&\textbf{Manufacturer and model}&\textbf{Cavity (mm)}&\textbf{Tray (mm)}&\textbf{Output (W)}\\\midrule
A&\href{https://www.panasonic.com/content/dam/Panasonic/au/en/PDF/Operating-Instructions-NN-ST23QMQPQ.pdf.pdf}{Panasonic NN-ST23QM}&$306\times214\times308$&255&800\\
B&\href{https://www.samsung.com/sg/business/microwave-ovens/solo/microwave-ovens-ms23k3513ak-sp/}{Samsung MS23K3513AK/SP}&$330\times211\times324$&288&800\\
C&\href{https://www.panasonic.com/content/dam/panasonic/au/en/PDF/Operating-Instructions-NN-ST64QWQPQ.pdf}{Panasonic NN-ST64QW}&$355\times251\times365$&340&1100\\
D&\href{https://www.panasonic.com/content/dam/panasonic/au/en/PDF/NN-ST78LS_NN-ST75LB_NN-ST75LW-user-manual.pdf}{Panasonic NN-ST75LW}&$398\times210\times470$&380&1100\\\bottomrule
\end{tabular}
\end{table}

The scalar expansion retains interference with much lower cost than a full vector solution. We kept 12 nearby modes to allow overlapping resonances \citep{zhou}. The count, damping and uniform floor are modelling choices. Damping avoids singular amplitudes and the floor prevents an isolated node from receiving zero power.

Let $W,H,D$ be the cavity dimensions in metres, and let $\xi,\upsilon,\zeta$ denote fractions along width, depth and height. For a scalar rectangular enclosure use the separable functions
\[
 \psi_{lmn}(\xi,\upsilon,\zeta)=
 \sin(l\pi\xi)\sin(m\pi\upsilon)\sin(n\pi\zeta),
\]
\[
 f_{lmn}=\frac{c_0}2\sqrt{(l/W)^2+(m/D)^2+(n/H)^2}.
\]
From $1\le l,m\le9$ and $1\le n\le6$, retain the twelve frequencies closest to $f_0=2.45$~GHz. With source position $s$ and observation point $v$, define
\[
 E(v)=\sum_j\frac{\psi_j(s)\psi_j(v)}{(f_j/f_0)^2-1+0.045i},
 \qquad I(v)=0.25+0.75\frac{|E(v)|^2}{\mathcal A(|E|^2)} .
\]
Here $j$ indexes retained triples. The observation point is $(1/2+x/W,1/2+y/D,z/H)$. For the footprint illustration in cavity C, $z=34\mm$ and the source is $(0.09,0.36,0.62)$. The field ensemble uses the distributions given below. The hypothetical fields omit load feedback and the appliances supply dimensional scales only.
\subsection{Electromagnetic deposition in a layered load}
For the 200 analytic exposures we prescribed the following unit-mean incident intensity,
\begin{equation}
 I(X,Y)=[1+a(2u-1)+b\cos(2\pi u)](1+0.32X+0.44XY).
\end{equation}

The first factor moves power between rings. The second adds directional variation without changing the ring mean.
Here $X=x/R$, $Y=y/R$ and $u=X^2+Y^2$. 
A layered approximation isolates the effect of local food and plate thickness while holding the incident pattern fixed. This simplification is motivated by the dependence of absorption on geometry \citep{deng,R02} and the role of supporting layers \citep{R03,R54}. The assumed dielectric properties define a model load. Material-specific predictions require measurements at the operating temperature \citep{safety,R10}.

Each column was treated as a locally planar air--food--plate--air stack at normal incidence. Following multilayer wave theory \citep{byrnes}, write $n_j=\sqrt{\epsilon_j}$ on the passive branch, $k_0=\omega/c$, $r_{jl}=(n_j-n_l)/(n_j+n_l)$ and $P_j(x)=\exp(ik_0n_jx)$. Subscript 0 denotes air. The effective amplitude reflection coefficient at the food--plate boundary and the forward amplitude at the upper food surface are
\begin{equation}
 g=\frac{r_{fp}+r_{p0}P_p^2(p)}{1+r_{fp}r_{p0}P_p^2(p)},\qquad
 A=\frac{1+r_{0f}}{1+r_{0f}gP_f^2(d)}.
\end{equation}
For depth $z$ measured from the upper surface, deposition per unit mean incident flux is
\begin{equation}
 q(X,Y,z)=k_0\,\mathrm{Im}(\epsilon_f) I(X,Y)
 \left|A[P_f(z)+gP_f(2d-z)]\right|^2 .
 \label{eq:q}
\end{equation}
The units of $q$ are inverse metres. The absorbed fraction in the food is $\eta=\mathcal A(\int_0^d q\,dz)$. Plate loss and radiation transmitted through the stack are excluded from this quantity. The model neglects lateral scattering, slope-induced refraction and interaction between neighbouring columns. It permits coherent vertical reflections but cannot reproduce resonances of the surrounding oven.

\subsection{Thermal response in the moving food}
We retain motion because the load traverses spatially varying fields \citep{chen}. A 60~s exposure follows the duration used by \citet{new1}, while the 12~s revolution follows \citet{turn12}. Using five complete turns separates persistent radial variation from incomplete angular coverage. Cosine modes satisfy insulated face conditions, and Fourier modes represent periodic motion \citep{dct74,fft65}. Fixed diffusivity isolates axial redistribution. Heat and moisture exchange during longer runs may require a coupled model \citep{R10}.

Let $T=60$~s and $\Omega T=10\pi$. Denote by $q_m$ the cosine coefficients of Eq.~\eqref{eq:q} with $I=1$ on $0\le z\le d$. For incident flux scale $F$ and volumetric heat capacity $C$, the rise obeys
\[
 \partial_t v=\alpha\partial_{zz}v+(F/C)q|_{I=1} I(r,\theta+\Omega t),
 \; v_z(0,t)=v_z(d,t)=0,\; v(z,0)=0 .
\]
With $I=\sum_k I_k(r)e^{ik\theta}$ and $\lambda_m=\alpha(m\pi/d)^2$, the final amplitude of each depth mode is
\[
 v_m(T)=\frac FC q_m\sum_k I_k(r)e^{ik\theta}H_{mk},\quad
 H_{mk}=\int_0^T e^{-\lambda_m(T-t)}e^{ik\Omega t}\,dt.
\]
For integer turns $H_{00}=T$ and otherwise $H_{mk}=(1-e^{-\lambda_m T})/(\lambda_m+ik\Omega)$. Thus angular structure disappears exactly from the depth mean. Higher depth modes retain a phase dependence because recently deposited energy has had less time to diffuse. The search retains $k=0$ only. The evaluation and footprint maps retain the full discrete spectrum of 128 angular samples and 48 cosine modes at depth midpoints.

\section{Formal genetic search}

\subsection{Chromosome and constraints}
We selected a radial representation to remove arbitrary plate orientation during full turns \citep{new7}. Cubic B-splines provide local control with continuous slopes \citep{splines}. Fifteen coefficients allow a central rise and several annular features. The taper forces a smooth join and the coefficient bounds prevent a vanishing base. These design choices specify the feasible family. They do not establish that the selected resolution is optimal.

The chromosome $c\in[-1.5,1.5]^{15}$ has units of mm. For $u=(r/80\mm)^2$ in the active disk, use a cubic spline $S_c(u)=\sum_i c_iN_i(2u-1)$ with 12 equal knot spans, simple interior knots and four copies of each endpoint. With $w=(1-u^3)^2$, set
\[
 b(c)=\frac{\int_0^1wS_c\,du}{\int_0^1w\,du},\qquad p_c=5+w(S_c-b(c)),\qquad d=h+5-p_c
\]
in millimetres. The area measure is uniform in $u$. Six-point Gauss--Legendre quadrature \citep{quad69} on every span integrates the degree-nine integrand exactly up to roundoff. The weighted centring gives $\int_0^1 (p_c-5)\,du=0$, preserving the volumes of both plate and food. Adding a constant to all entries gives the same surface. The annulus from 80 to 100~mm has thickness 5~mm and the entire underside lies at zero height. Under ideal contact the support disk contains the projection of any load confined to the active disk. The STL uses 100 radial subdivisions and 240 sectors. Print distortion and material properties require separate checks.

\subsection{Fitness and quadrature}
We compare equal food volumes because changes in portion geometry affect heating \citep{deng}. Dividing each loss by its own flat score gives equal weight to proportional improvements. The training average approximates a specified distribution of loads \citep{shapiro}. The search uses a lookup table to avoid repeatedly solving identical column problems. Direct scoring of finalists removes the interpolation step.

For each scenario $s$ let $a_j=\int_0^{d_j}v_j\,dz$ and $b_j=\int_0^{d_j}v_j^2\,dz$ under unit intensity. Use a consistent length unit throughout, $u_j=(j-1/2)/n$, $j=1,\ldots,n$, and $L_j=\bar I_s(r_j)$. For nominal mean fill $h$ the numerical score and objective are
\[
 U_s(c)=\sqrt{\max\left(0,\frac{hn\sum_j b_j L_j^2}{(\sum_j a_j L_j)^2}-1\right)},\quad
 D(c)=\frac1{71}\sum_{s=1}^{71}\frac{U_s(c)}{U_s(0)}.
\]
All flat scores are positive. The search uses $n=64$ rings and 128 azimuths. Each column uses 48 depth midpoints. We tabulate $a,b$ at thicknesses 2 to 8~mm in steps of 0.01~mm and interpolate both moments linearly. The unit-intensity solution may be divided by $T$ since the constant cancels. The nominal design uses $h=10$~mm and $\epsilon_f=52+14i$.

\subsection{Population update and selection}
A genetic algorithm can combine local shape features without differentiating the wave model \citep{holland,ga}. Tournament selection provides a rank-based parent rule \citep{select96}. Three elite slots preserve strong candidates while leaving most of the population free to vary. Decreasing mutation size permits broad early changes and finer late adjustments. We fixed the search budget before ranking finalists. Numerical arrays, optimization and plots use NumPy, SciPy and Matplotlib \citep{numpy,scipy,matplot}.

For each seed $s=0,\ldots,99$ we initialize NumPy's PCG64 generator, draw a $72\times15$ array of independent uniform values on the feasible interval and replace row one by zero. At each $g=0,\ldots,100$ we sort the rows in ascending order of $D$ using NumPy argsort and store the first row $c^*_{sg}$. At $g=100$ we stop. At other generations the first three sorted rows survive unchanged.

For each of 69 offspring draw two independent triples of row indices uniformly with replacement. Each parent is the lowest-loss row in its triple, with first occurrence resolving ties. For parents $a,b$ and each coordinate $i$, draw independent $B_i\sim\mathrm{Bernoulli}(0.5)$, $M_i\sim\mathrm{Bernoulli}(0.13)$ and $Z_i\sim N(0,1)$. Set
\[
 c'_i=\mathrm{clip}_{[-1.5,1.5]}\left(B_i a_i+(1-B_i)b_i+
 M_i(0.5-0.4g/100)Z_i\right).
\]
Stack the three elites above the offspring and repeat. This gives 727,200 population entries including elites and initialization. The genetic stage uses no early stopping or test-based selection. The code draws all first-parent triples, then all second-parent triples, crossover masks, mutation masks and Gaussian deviates in that order.

Recompute $D(c^*_{s,100})$ directly at 128 rings without moment interpolation. The minimum over seeds fixes the geometry, with the first seed resolving ties. For the learning curve, evaluate each saved winner retrospectively using the 128-ring interpolated moments on all 744 eligible test cases. Average the percentage improvements within each run, then compute the mean and the sample standard deviation divided by ten across runs. The profiles in Fig.~4 follow the best training candidate at generations 3, 6, 9, 12, 15, 18 and 21 in the run with seed 67. Step zero is the unmodified flat member of the starting population. The best initial candidate across runs averaged 5.794\% improvement. The plot uses the flat control for the origin and the saved winners after updates 1 through 21. We evaluated the diameter at 401 equally spaced positions using the spline before local refinement. The profiles track the incumbent at each generation and need not be direct ancestors of one another.

\subsection{Targeted design and independent draws}
We chose a 10\% deficit over the inner quarter as a simple operational screen after exploratory modelling. Its threshold is a design choice. Freezing it before drawing evaluation cases limits selection bias \citep{cawley10}. The reference disk and screening rule remain identical for every tested geometry.

The screening criterion was fixed before evaluation. The reference ratio uses depth-averaged temperature rise. For a flat, homogeneous disk, the integrated column response is identical at every radius up to the incident dose. Hence the ratio follows directly from the field and does not require outcomes on the shaped plate.

Draw $W,H,D$ independently and uniformly in $[306,398]$, $[210,251]$ and $[308,470]$~mm. Sample source coordinates independently in $[0.05,0.14]$, $[0.16,0.84]$ and $[0.32,0.72]$, exchanging the first two coordinates with probability one half. Draw the observation height uniformly from 26 to 38~mm. Use the 12-mode construction above. These ranges interpolate between appliance dimensions and permit hypothetical combinations. They do not represent a survey of appliances. PCG64 seeds 4391 and 71931 generate 192 training fields and 400 new test fields. A separate analytic test uses seed 51325 with $a,b$ uniform on $[-0.65,0.65]$ and $[-0.48,0.48]$, rejecting draws with $|a|+|b|>0.95$.

Bounded refinement permits small local adjustments without violating the geometric limits. Average adjacent pairs of the 128 radial intensities for the 64-ring search. Use the same genetic settings, then minimize the direct 128-ring training objective from the best finalist by L-BFGS-B \citep{lb95} with the same box constraints and function tolerance $10^{-12}$. Refinement changed the training gain by less than 0.001 percentage points. The all-field control repeats these steps with all 192 fields. Figure~4 uses interpolated moments and 128 rings before refinement. For the test results we compute the first moment from the zero harmonic and the second by Parseval's identity with all angular modes. The discrete volume uses the sum of sampled depths. 

Resampling complete fields preserves the dependence among four load settings that share one exposure. We used percentile bootstrap limits \citep{boot79}. They describe variability across generated fields and omit uncertainty in the governing physics.

We retained all four paired loads for each sampled field in each bootstrap draw (seed 737). For a field with gain $J$ the screened gain is $J\mathbf{1}\{C\le0.90\}$. Under independent normal measurement error with standard deviation 0.05 its expectation is $J\Phi((0.90-C)/0.05)$, where $\Phi$ is the standard normal distribution function. This sensitivity calculation assumes that the underlying field persists across trials. The broader test uses the same fields and 12 alternative loads per field.

\subsection{Reconstruction of the rotating footprints}
The sector, looped footprint and disk introduce different edges and gaps at a common mean fill. This isolates geometry, which influences field overlap and transport \citep{R02,new6,new8}. The assumed coupling and heat capacity set an illustrative scale for temperature rise and cancel from normalized spread.

All masks use millimetres and share the origin. The pizza sector has radius $L=113$, half-angle $a=0.45$ radians and apex $(0,2L\sin(a)/(3a))$, pointing along the negative $y$ direction from the apex to the arc. The soft pretzel is the union of disks of radius 9 centred at
\[
 (x,y)=22(\sin t+2\sin 2t,\;\cos t-2\cos 2t),
\]
with $t=2\pi j/4096$ for $j=0,\ldots,4095$. Strand crossings count once. The potato cake has radius 65. Set $d=10+\mathcal A_{\rm mask}(p)-p$ within each mask. We resolve 513 equally spaced radii and 128 angles, then use bilinear interpolation to a square grid with 512 cells across 160~mm. The sector centroid lies within 0.003~mm of the axis after rasterization. We average the two central depth samples for each pixel and weight the whole-volume mean by local depth. The source scale is $F=0.2(600)/(\pi\,0.08^2)$~W/m$^2$. The same incident field acts on the flat and shaped cases.

\subsection{Matched placement and centre of mass}
Position influences heating \citep{pitch,new1}. The surface redistributes food even when two footprints coincide, so we matched mass centroids to isolate the plate contrast.

For a disk of radius $a$ displaced a distance $s$ along the positive horizontal axis, an occupied ring at radius $r$ spans angles $[-\phi,\phi]$. Set $\phi=\pi$ for $r\le a-s$. Otherwise, for $a-s<r<a+s$,
\[
 \phi=\arccos\frac{r^2+s^2-a^2}{2rs},\qquad
 dA=2r\phi\,dr.
\]
At $s=0$ every occupied ring is complete. With constant density, a level upper surface and $d=10+\mathcal A_s(p)-p$ in millimetres, the horizontal centre-of-mass distance is
\[
 \delta(s)=\frac{\int d(r)\,r(\sin\phi/\phi)\,dA}{\int d(r)\,dA}.
\]
The other horizontal component vanishes by symmetry. For the flat plate $s=\delta$. For the shaped plate we solved the scalar equation for $s$ by Brent's bracketed method \citep{brent71} and verified agreement within $10^{-6}$~mm. Thus the footprint centres can differ slightly. We fixed the nominal permittivity and the field classification from the full reference disk. We interpolated ring-averaged intensities by cubic splines \citep{splines} in squared normalized radius using 128 samples, with cubic continuation at the endpoints. We integrated each complete and partial interval separately by 192-point Gauss--Legendre quadrature in squared radius and radius respectively. Halving the node count changed the field-averaged effects by less than 0.001 percentage points. We resampled 186 whole fields with replacement 10,000 times using seed 2401 and identical indices for every position. The percentile bands are pointwise. The supplied data also retain all 214 fields outside the defined range.

\section{Independent component checks}
\subsection{Reconstruction of published values}
A plane wave of amplitude $\exp(ik_0\sqrt{\epsilon}z)$ loses power by a factor $e$ over the distance $d_p=[2k_0\,\mathrm{Im}\sqrt{\epsilon}]^{-1}$. We used the 2.45~GHz dielectric entries in Table~3 of \citet{safety} without fitting any parameters. Table~\ref{tab:penetration} preserves the published rounding. For example, the large difference between potato and corn oil arises directly from the imaginary part of the refractive index. Using amplitude decay instead would double all seven depths.

\begin{table}[htbp]\setlength{\tabcolsep}{3pt}\centering\small
\caption{Power penetration at 2.45~GHz. Depths are in mm and temperatures in $^\circ$C. The signed error is $100(d_p/d_{\rm ref}-1)$.}\label{tab:penetration}
\setlength{\tabcolsep}{4pt}\begin{tabular}{lccccc}\toprule
{\bfseries\boldmath Material} & {\bfseries\boldmath Temp.} & {\bfseries\boldmath $\epsilon$} & {\bfseries\boldmath Published} & {\bfseries\boldmath Computed} & {\bfseries\boldmath Error (\%)}\\\midrule
Pure water&20&$78.2+10.3i$&16.8&16.756&$-0.260$\\
Saline (0.5\%)&23&$75.8+15.6i$&10.9&10.926&0.236\\
Tap water&20&$80+14i$&12.5&12.489&$-0.086$\\
Tap water&80&$61.2+4i$&38.0&38.109&0.286\\
Corn oil&25&$2.5+0.14i$&220&220.032&0.015\\
Apple&22&$57+12i$&12.3&12.320&0.160\\
Potato&25&$54+16i$&9.0&9.040&0.444\\\bottomrule
\end{tabular}\end{table}

For a perfectly conducting empty rectangular enclosure, separation of variables gives
\[
 f_{lmn}=\frac{c_0}{2}\sqrt{(l/L_x)^2+(m/L_y)^2+(n/L_z)^2}.
\]
We used $c_0=299792458$~m/s and $(L_x,L_y,L_z)=(410,320,250)\mm$ for the 20 mode triples in Table~1 of \citet{zhou}. The $(2,4,9)$ mode gave 5758.91~MHz, within 1~MHz of the published 5759.5~MHz. Across the reported frequencies from 5759.5 to 5844.5~MHz the mean absolute percentage error was 0.013\% and the maximum was 0.048\%. The paired inputs and outputs are in \texttt{modes.csv}. The frequency range belongs to the reference enclosure. This analytical comparison tests the dimensional and mode conventions independently of the plate optimization.

For a slab of thickness $d=16\mm$ with insulated faces we initialized the relative rise to $1+0.5\cos(\pi z/d)$. Its exact solution at time $t$ is $1+0.5\exp[-\alpha t(\pi/d)^2]\cos(\pi z/d)$. At 96 midpoints and 60~s the largest absolute error was $4.44\times10^{-16}$ (Fig.~\ref{fig:verification}). A single resolved cosine tests the thermal decay factor and normalization, while a nonsmooth deposition profile also incurs truncation error.

\fig{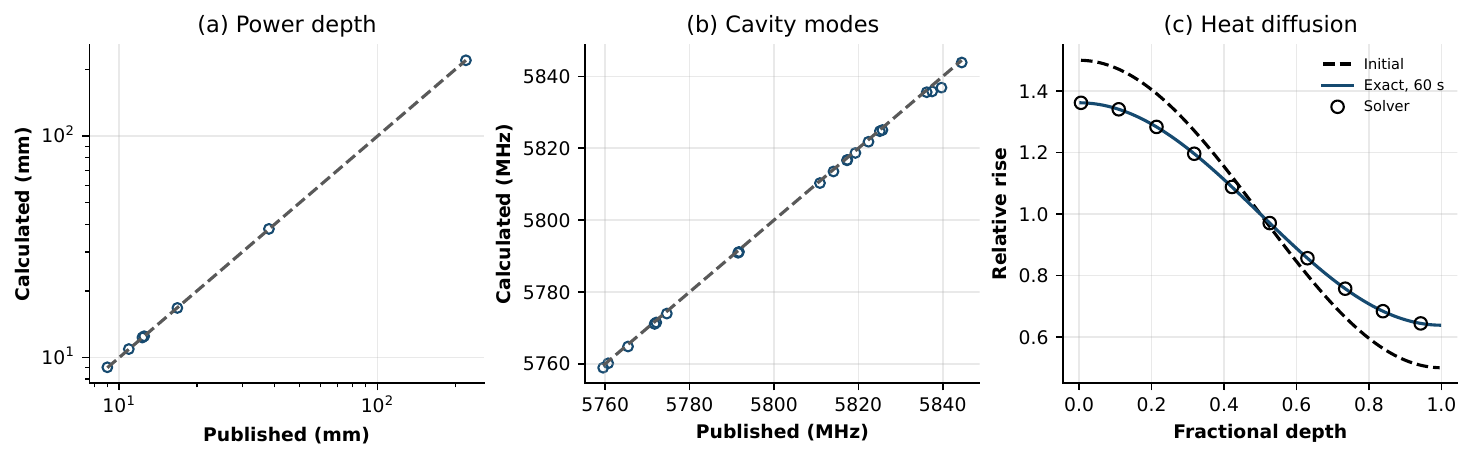}{1}{Published and reconstructed values. (a) Power penetration on logarithmic axes. (b) Empty-cavity frequencies. Diagonals indicate equality. (c) Exact and computed decay of a thermal mode.}

\section{When can a single plate serve every load?}
\subsection{Loss, regret and acceptable performance}
Food geometry and composition can favour different heating patterns \citep{R02,new2}. We therefore distinguish a guarantee over every case from a low average loss. The propositions and the two-region counterexample below are conditional derivations for this study.

Let $s=(f,o,\xi)$ describe food $f$, appliance $o$ and operating conditions $\xi$. A food specification includes geometry, permittivity, volumetric heat capacity and thermal diffusivity. Let $\Theta$ be a nonempty compact set of feasible designs. A finite catalogue is a special case. Feasibility can include a common footprint, minimum thickness and admissible curvature. Design-dependent food domains are allowed if the amount of food is conserved.

For a fixed evaluation time, let $v_{\theta s}(x)$ be the local temperature rise. Write $d\mu_{\theta s}$ for the volume measure normalized to one on the occupied food region. Define
\begin{align}
 m_{\theta s}&=\int v_{\theta s}\,d\mu_{\theta s},\\
 U_s(\theta)&=\frac{\big[\int(v_{\theta s}-m_{\theta s})^2
                d\mu_{\theta s}\big]^{1/2}}{m_{\theta s}}.
\end{align}
Assume $m_{\theta s}>0$ and continuity of $U_s$ in $\theta$. A minimum acceptable rise or a limit on energy consumption can be imposed separately. Otherwise uniform but negligible heating could be preferred. For the finite comparison we use the normalized rise loss alone.

Set $u_s=\min_{\theta\in\Theta}U_s(\theta)$ and $r_s(\theta)=U_s(\theta)-u_s$. Thus $r_s$ measures additional nonuniformity relative to the best available design for that scenario. The set $A_s(\delta)=\{\theta:r_s(\theta)\leq\delta\}$ contains designs within an absolute tolerance $\delta$ of the scenario minimum. Universal optimality means membership in $\bigcap_s A_s(0)$. Universal adequacy at tolerance $\delta$ means membership in $\bigcap_s A_s(\delta)$. A third question, whether a plate beats a fixed reference for all scenarios, uses a different threshold $U_s(\theta_{\rm ref})$ and can have a different answer.

\begin{proposition}[A finite certificate for a uniform guarantee]
For any collection of scenarios let $\Delta=\min_{\theta\in\Theta}\sup_s r_s(\theta)$, with extended real values allowed. A uniformly $\delta$-adequate design exists exactly when $\delta\geq\Delta$. Whenever none exists, a finite subset of scenarios already rules it out.
\end{proposition}
\begin{proof}
The pointwise supremum of continuous functions is lower semicontinuous. It attains its infimum on the compact feasible set. Its $\delta$-sublevel set is exactly $\bigcap_s A_s(\delta)$. If this intersection is empty, the complements of the closed sets $A_s(\delta)$ form an open cover of $\Theta$. Compactness yields a finite subcover. Its scenario indices give the asserted certificate.
\end{proof}

\subsection{Continuous design families}
\begin{proposition}[Separated minima]
Suppose two scenarios have minimizers $\theta_A,\theta_B$ separated by $d=\|\theta_A-\theta_B\|>0$ and satisfy global growth bounds
$r_i(\theta)\geq c_i\|\theta-\theta_i\|^p$ for $c_i>0$, $p\geq1$ and $i=A,B$. Then
\begin{equation}
 \Delta\ \geq\
 \left(\frac{d}{c_A^{-1/p}+c_B^{-1/p}}\right)^p .
\end{equation}
\end{proposition}
\begin{proof}
If both regrets are at most $t$, the triangle inequality gives
$d\leq\|\theta-\theta_A\|+\|\theta-\theta_B\|
\leq t^{1/p}(c_A^{-1/p}+c_B^{-1/p})$. Rearranging and minimizing proves the result.
\end{proof}

These assumptions must hold globally. We have not established them for the spline family. In particular, adding a common constant to all genes leaves the centred surface unchanged, so Euclidean separation of raw chromosomes alone has no physical meaning.

\subsection{A physical two-region example with an exact bound}
Consider a restricted passive plate that sends fraction $x\in[0,1]$ of a common incident energy budget to the central region and $1-x$ to an outer region of equal volume. The split is assumed independent of the food. Let $a_s,b_s>0$ convert these incident energies to rises in the two regions, including their respective absorption and heat capacity. Neglect lateral exchange over the observation interval. The rises are proportional to $a_s x$ and $b_s(1-x)$. Their coefficient of variation is
\begin{equation}
 U_s(x)=\frac{|a_s x-b_s(1-x)|}{a_s x+b_s(1-x)}.
\end{equation}
Perfect uniformity requires $x_s=b_s/(a_s+b_s)$. Thus two foods with distinct ratios $b_s/a_s$ have incompatible optima even when every split is available. For $0<x<1$, write $z=\log[x/(1-x)]$ and $\ell_s=\log(b_s/a_s)$. Direct substitution gives
\begin{equation}
 U_s(x)=\tanh\left(\frac{|z-\ell_s|}{2}\right).
\end{equation}
For bounded $\ell_s$ the largest distance from $z$ is minimized at the midpoint of the two extreme log-ratios. This follows since the sum of the distances to the extrema is at least their separation, with equal distances at the midpoint. Monotonicity of $\tanh$ gives the exact worst-case optimum
\begin{equation}
 z_{\rm wc}=\frac{\ell_{\min}+\ell_{\max}}{2},\qquad
 \min_x\sup_s U_s(x)=\tanh\left(\frac{\ell_{\max}-\ell_{\min}}4\right).
\end{equation}
For ratios $1/2$ and $2$, the individual splits are $1/3$ and $2/3$. The minimax split is $1/2$ with loss $1/3$. This is an analytic example, not a fitted food measurement. A real dielectric plate can redistribute the field in a load-dependent way. The fixed-split assumption therefore limits this theorem to the stated class. If all ratios agree, the same calculation gives a common optimum.

\section{Design for an expected mix of meals}
\subsection{The target distribution}
A tray designed for repeatable meals can be optimized against a weighted scenario distribution. The empirical counterpart follows the sample-average principle \citep{shapiro}. The analytic two-region calculation illustrates what changes when the objective shifts from worst-case to expected loss.

Let $\pi_f$ be the frequency of a food type and $P(do,d\xi\mid f)$ its conditional distribution of appliances, placements and portions. There is no independence assumption. Choose the fixed plate by
\begin{equation}
 \theta^\star\in\arg\min_{\theta\in\Theta}
 R(\theta),\qquad
 R(\theta)=\sum_f\pi_f\int U_{f,o,\xi}(\theta)\,P(do,d\xi\mid f).
\end{equation}
For continuous losses dominated by an integrable envelope, dominated convergence gives continuity of $R$ and compactness gives existence. Subtracting the constant $\mathbb E[u_s]$ shows that minimizing mean loss is equivalent to minimizing expected regret. Moreover, $\min R-\mathbb E[u_s]=0$ exactly when a single design is optimal almost surely, since a nonnegative random variable has zero expectation exactly when it vanishes almost surely. Rare scenarios of zero probability do not affect this statement. A worst-case requirement would include them.

\subsection{An exact analytic rule for the two-region example}
For finitely many foods with positive weights $w_i$ summing to one, retain the original coefficient of variation. Between two consecutive distinct log-ratios, every term $\tanh(|z-\ell_i|/2)$ is concave because its argument is affine and nonnegative there and $\tanh$ is concave on $[0,\infty)$. A concave function on an interval has a minimum at an endpoint. Outside the extreme log-ratios all terms decrease toward the nearest extreme. An exact solution is consequently
\begin{equation}
 z^\star\in\arg\min_{z\in\{\ell_1,\ldots,\ell_n\}}
 \sum_i w_i\tanh(|z-\ell_i|/2),\qquad
 x^\star=\frac{e^{z^\star}}{1+e^{z^\star}}.
\end{equation}
If the split is constrained to a closed subinterval of $(0,1)$, include the two feasible endpoints and remove infeasible candidates. With two equally likely ratios $1/2$ and $2$, either individual optimum gives mean loss $0.30$, below the minimax split's $1/3$. Average and worst-case designs answer different questions.

\subsection{Uncertain frequencies and continuous optimization}
Let $M_{ij}=U_i(\theta_j)$. If $0\leq M_{ij}\leq M_{\max}$ and the true weights $w$ differ from assumed weights $\hat w$, the excess risk of the plug-in design is bounded by
\begin{equation}
 R_w(\theta_{\hat w})-R_w(\theta_w)
 \leq M_{\max}\|w-\hat w\|_1 .
\end{equation}
Indeed, insert the two risks under $\hat w$. Their difference is nonpositive by optimality, while the error for either fixed plate is at most $M_{\max}\|w-\hat w\|_1/2$ because the positive and negative weight discrepancies have equal mass. This gives a sensitivity bound without assuming representative sampling.

For a continuous parameter vector, a solvable special case is the quadratic response
$U_i(\theta)=u_i+\tfrac12(\theta-\theta_i)^\top Q_i(\theta-\theta_i)$
with symmetric positive semidefinite $Q_i$. Let $Q=\sum_i w_i Q_i$ be positive definite. Differentiation gives the unique unconstrained solution
\begin{equation}
 \theta^\star=Q^{-1}\sum_i w_iQ_i\theta_i.
\end{equation}
Completing the square gives projection in the metric induced by $Q$ for a closed convex constraint set. This solution applies to the quadratic special case. The wave response can be nonconvex, so we report the achieved genetic fitness and the independent direct evaluation.

For the numerical search we apply this expected-loss formulation to $U_s/U_s(0)$ with equal probabilities on the 71 eligible training patterns. Normalization assigns greater weight per unit of absolute change to fields with a smaller flat score.

\section{Paired physical experiment protocol}
\textbf{Prospective protocol.} The design below specifies a test to be performed. The numbers in the physical-results template are fictional. Do not use them for power calculations or as observed effects.

\subsection{Prototype and appliance checks}
Fabricate both 200~mm plates from the same batch and process. The CAD units are mm. Record the printer, feedstock, firing or curing schedule, surface treatment and any shrinkage correction. Qualify the finished material and finish for the intended microwave and food-contact conditions before any heating. An STL specifies geometry alone. Measure dielectric properties near 2.45~GHz because plate loss and reflection enter the model \citep{byrnes,R54}. Measure thickness along two perpendicular diameters every 5~mm. The proposed acceptance limits are a maximum absolute profile deviation of 0.20~mm and no detectable rocking on a level reference surface with a 0.10~mm gauge. Check loaded and unloaded clearance for a full revolution.

Select five turntable ovens with a nominal 600~W setting and record cavity dimensions, duty cycle, measured power, turn period and instrument identifiers. Measure speed from video of three revolutions under a reference load. Log actual speed without forcing the model value. For each oven, screen three fresh, centred disks of instant mashed potato prepared from the same product at the manufacturer's water ratio. Use a 160~mm diameter template and 10~mm mean depth. Use the arithmetic mean of the three per-disk ratios $C$. Retain ovens on both sides of 0.90 and keep these 15 screening runs separate from the paired analysis. The choice of a deformable reference follows previous work on mashed potato as a model load \citep{R10}.

\subsection{Allocation, preparation and timing}
Use five independently prepared blocks for each combination of oven and food. Use mash, cooked rice, cooked short pasta, diced cooked chicken, pizza and lasagna. Freeze the product identifier, recipe, moisture specification, preparation instructions and storage interval in the recipe log before the main study. In a separate pilot, form each product into a 160~mm disk of nominal 10~mm mean depth on the flat control and take the mean mass of three portions as that product's target. Use a removable template. For pizza and lasagna cut matched disks from the same batch and record actual thickness and contact gaps. Record departures from the nominal shape. The food categories are transfer tests and need not reproduce the idealized masks.

For each block prepare two fresh portions within 1\% of target mass and 1\% of each other, equilibrated to $5\pm1~^\circ$C. Use the supplied allocation with seed 417, which randomizes block order and plate order within blocks. Match initial mean temperatures within 0.5~K. Reset plate and cavity to $22\pm2~^\circ$C before each trial. Centre the footprint within 2~mm of the axis and align the starting mark within 5 degrees. Record the actual offset. Heat for $60\pm1$~s at the 600~W setting with the turntable operating. Record energy drawn at the outlet in Wh, start angle, duration, completed turns, mass and plate temperature. Use a fresh specimen for each of the 300 runs. The proposed replication count is a feasibility allocation. Use pilot variance to confirm precision before locking it.

\subsection{Temperature acquisition}
Surface temperature alone can miss interior gradients \citep{mullin93,measure}. Use a registered multi-probe fixture outside the oven, with 24 calibrated fine probes and simultaneous acquisition. Check the sensors against a reference at two temperatures bracketing the expected range and require deviations within 0.2~K. Qualify response time and transfer delay in the pilot. Take a baseline at each site just before heating, then remove the fixture. After switch-off, register the fixture to the plate mark, insert within 5~s and acquire all channels at 1~Hz. Use the readings at $10\pm1$~s for the primary endpoint and at $60\pm1$~s for a separate standing-time analysis \citep{new12}. Do not equate the delayed measurement with the simulated switch-off temperature.

Divide the disk into four equal-area rings and three equal sectors. For ring $j=1,\ldots,4$ sample at $r_j=80\sqrt{(j-0.5)/4}$~mm. Use azimuths $0,120,240$ degrees and fractional depths 0.25 and 0.75 from the top at each position. Adjust insertion stops to local depth. Each point represents half the local column over one of twelve equal-area cells. Weight by occupied cell area times mean local depth divided by two. Sum the first ring for the central ratio. Photograph the template and record coordinates in the food frame. A missed site, unacceptable timing, turntable stall or failed instrument check invalidates the primary trial. Retain the record and reason, exclude the incomplete pair and report all losses. Never discard a run on the basis of its temperature pattern.

\subsection{Analysis and reporting}
Compute the volume-weighted mean and population standard deviation of site rises and divide the latter by the former. Flag nonpositive means for review. For each endpoint, subtract flat from shaped within complete blocks. Average block contrasts within food and oven, foods within oven and then the five ovens equally. Report all five oven estimates. Use a descriptive interval $\bar d\pm t_{0.975,4}s_d/\sqrt5$ for the oven-level differences \citep{student08}. With only five ovens, screening strata may be too small for inference. Report stratum counts and individual effects. A missing oven--food cell stops the planned analysis. The secondary outcomes are mean, minimum and maximum sampled rises and input energy. The paired difference in $U$ has different units from the relative simulation gain. The fictional table uses invented oven summaries solely to check the reporting format.

\section{Sensitivity analysis}
\subsection{Fixed population and ranges}
One-factor sweeps isolate individual changes near a specified operating point. They cannot quantify interactions or rank global importance \citep{sa10}. We retained the 186 cases selected at 2.45~GHz, each with four perturbations. Each load has depth $h_0\pm0.25$~mm and complex relative permittivity $s(52+14i)$ multiplied by 0.98 or 1.02. Each sweep changes only the named factor. The following stress ranges are modelling choices around the reference exposure \citep{new1,turn12,zhou}. They are not distributions of consumer use.
\begin{center}
\begin{tabular}{lccc}\toprule
\textbf{Factor}&\textbf{Baseline}&\textbf{Range}&\textbf{Step}\\\midrule
Time (s)&60&30--90&5\\
Rotation (rpm)&5&2.5--7.5&0.5\\
Frequency (MHz)&2450&2400--2500&10\\
Nominal depth (mm)&10&8--12&0.5\\
Permittivity scale $s$&1&0.8--1.2&0.05\\
Diffusivity ($10^{-7}$ m$^2$/s)&1.4&1.0--1.8&0.1\\\bottomrule
\end{tabular}
\end{center}
We plotted free-space wavelength $c_0/f$, distinct from the wavelength inside food. The same cavity dimensions, source coordinates and observation plane were reused at each frequency. We recomputed the 12 nearest modes, weights, normalization and layered propagation. A change in the retained modes can introduce abrupt changes. We did not rescreen or reoptimize. A uniform change in source power cancels algebraically in $U$ under the linear fixed-property assumptions.

\subsection{Partial turns and verification}
When $T$ and $\Omega$ vary, retaining only the response for complete turns would bias the time and speed panels. Integrating the source harmonic in Appendix A.3 gives
\[
 H_{mk}(T)=\frac{\exp(ik\Omega T)-\exp(-\lambda_m T)}
 {\lambda_m+ik\Omega},\qquad H_{00}=T .
\]
Here $\Omega=2\pi\,\mathrm{rpm}/60$. The solver uses $H_{mk}/T$ because the common scale cancels. We retained all resolved harmonics and used Parseval's identity for the second moment. The implementation verifies agreement with each field's baseline mean gain before generating the sweeps. At each setting we averaged the four paired gains per field and bootstrapped the 186 field means with 10,000 resamples using seed 4711. The same index draws were used across settings. Bands are pointwise. None of the fictional physical values enter this calculation.

\end{document}